\documentclass[11pt]{elsarticle}

\usepackage{amsmath,amssymb,amsthm,array}
\usepackage{lmodern}
\usepackage[a4paper,left=3cm,right=3cm,top=3.5cm,bottom=3.5cm]{geometry}
\usepackage[unicode]{hyperref}
\newtheorem{thm}{Theorem}[section]
\newtheorem{lem}[thm]{Lemma}
\newtheorem{pro}[thm]{Proposition}
\newtheorem*{rem}{Remark}

\numberwithin{equation}{section}

\begin{document}

\begin{frontmatter}
\title{A restricted sumset analogue of Chowla's theorem\tnoteref{mytitlenote}}
\tnotetext[mytitlenote]{This work was supported by the National Natural Science Foundation of China (Grant No. 12101007) and the Natural Science Foundation of Anhui Province (Grant No. 2008085QA06).}
\author[mymainaddress]{Yujie Wang\corref{mycorrespondingauthor}}
\ead{wangyujie9291@126.com}
\cortext[mycorrespondingauthor]{Corresponding author}
\address[mymainaddress]{School of Mathematics and Statistics, Anhui Normal University, Wuhu 241002, P. R. China}
\begin{abstract}
Let $m\geqslant2$ and let $A$ and $B$ be two nonempty subsets of $\mathbb Z_m$ such that $0\in B$ and $\gcd(b,m)=1$ for all $b\in B\setminus\{0\}$.
Write
$$A\mathbin{\widehat{+}}B=\{a+b:a\in A,\ b\in B,\ a\neq b\}.$$
In this paper, we prove that, if $A\neq B$, then
$$|A\mathbin{\widehat{+}}B|\geqslant\min\{m,|A|+|B|-2-\varepsilon(B)\},$$
where $\varepsilon(B)=0$ if $|\{2b:b\in B\}|=|B|$ and $\varepsilon(B)=1$ otherwise.
\end{abstract}
\end{frontmatter}
\thispagestyle{plain}

\section{Introduction}
Let $A$ and $B$ be two finite nonempty subsets of an abelian group $G$.
Define the sumset
$$A+B=\{a+b:a\in A,\ b\in B\}$$
and the restricted sumset
$$A\mathbin{\widehat{+}}B=\{a+b:a\in A,\ b\in B,\ a\neq b\}.$$
Write $2^{\wedge}A=A\mathbin{\widehat{+}}A$ and $d\cdot A=\{da:a\in A\}$ for any integer $d$.

Let $p$ be a prime. For two nonempty subsets $A$ and $B$ of $\mathbb Z_p$, the Cauchy--Davenport theorem \cite{Cauchy,Davenport} gives
$$|A+B|\geqslant\min\{p,|A|+|B|-1\}.$$
In 1935, Chowla \cite{Chowla} obtained the following result.

\begin{thm}\label{thm:Chowla}
Let $m\geqslant2$ and let $A,B\subseteq\mathbb Z_m$ be nonempty.
If $0\in B$ and $\gcd(b,m)=1$ for all $b\in B\setminus\{0\}$, then
$$|A+B|\geqslant\min\{m,|A|+|B|-1\}.$$
\end{thm}

Let $G$ be a finite abelian group, $0\in B\subseteq G$ and $\langle B\rangle=G$.
Hamidoune, Serra and Z\'emor \cite[Corollary 8 in the arXiv version]{HSZ} proved that if
$\operatorname{ord}(b)\geqslant |B|-1$ for all $b\in B\setminus\{0\}$, then
$$|A+B|\geqslant\min\{|G|,|A|+|B|-1\}$$
for every nonempty subset $A$ of $G$.
In Theorem \ref{thm:Chowla}, if $|B|\geqslant2$, then $\langle B\rangle=\mathbb Z_m$ and $\operatorname{ord}(b)=m$ for all $b\in B\setminus\{0\}$.

In 1994, Dias da Silva and Hamidoune \cite{DH} proved the conjecture of Erd\H{o}s and Heilbronn. In particular, for $A\subseteq\mathbb Z_p$, we have
$$|2^{\wedge}A|\geqslant\min\{p,2|A|-3\}.$$
The following result is due to Alon, Nathanson and Ruzsa \cite{ANR0,ANR} for $|A|\neq |B|$ and to K\'arolyi \cite{Karolyi2} for $|A|=|B|$ and $A\neq B$.

\begin{thm}\label{thm:prime}
Let $p$ be a prime and let $A,B\subseteq\mathbb Z_p$ be nonempty. If $A\neq B$, then
$$|A\mathbin{\widehat{+}}B|\geqslant\min\{p,|A|+|B|-2\}.$$
\end{thm}

Let $G$ be a finite group of order greater than one and let $p(G)$ be the least prime divisor of $|G|$.
Let $A,B\subseteq G$ be nonempty.
Balister and Wheeler \cite[Theorem 1.10]{BW} proved that
$$|\{ab:a\in A,\ b\in B,\ a\neq b\}|\geqslant\min\{p(G),|A|+|B|-3\}.$$
If $G$ is nilpotent and $A\neq B$, Du and Pan \cite[Theorem 1.1]{DuPan} improved the lower bound to
$\min\{p(G),|A|+|B|-2\}$.

In this paper, we consider an analogue of Theorem \ref{thm:prime} in $G=\mathbb Z_m$.
We say that $B$ satisfies Chowla's condition if there exists $b_0\in B$ such that
$$\gcd(b-b_0,m)=1\quad\text{for all }b\in B\setminus\{b_0\}.$$
Suppose that $B$ satisfies Chowla's condition. Since $|A+B|=|A+(B-b_0)|$ and
$$A+B=(A\mathbin{\widehat{+}}B)\cup 2\cdot(A\cap B),$$
by Theorem \ref{thm:Chowla} applied to $A$ and $B-b_0$, we have
$$|A\mathbin{\widehat{+}}B|\geqslant\min\{m,|A|+|B|-1\}-|2\cdot(A\cap B)|.$$
If $|A\cap B|\leqslant1$, then $|A|+|B|\leqslant m+1$ and
$|A\mathbin{\widehat{+}}B|\geqslant|A|+|B|-2$.

Put
$$\varepsilon(B)=\left\{\begin{array}{ll}
0,&\text{if } |2\cdot B|=|B|,\\
1,&\text{if } |2\cdot B|<|B|.
\end{array}\right.$$
The main result of this paper is the following.

\begin{thm}\label{thm:main}
Let $m\geqslant2$ and let $A,B\subseteq\mathbb Z_m$ be nonempty such that $A\neq B$ and $B$ satisfies Chowla's condition. Then
$$|A\mathbin{\widehat{+}}B|\geqslant\min\{m,|A|+|B|-2-\varepsilon(B)\}.$$
\end{thm}

Since $G=\mathbb Z_m$, we have
$$1+\varepsilon(B)=\max_{z\in G}|\{b\in B:2b=z\}|\leqslant \gcd(2,m).$$
In particular, if $m$ is odd, then $\varepsilon(B)=0$.
Suppose that $m=2q$ with $q>1$ odd and that $B$ satisfies Chowla's condition.
All nonzero elements of $B-b_0$ are odd and $q\notin B-b_0$.
Hence $q\notin B-B$ and $\varepsilon(B)=0$.
For composite $m$, Theorem \ref{thm:main} improves
the bound of Du and Pan \cite{DuPan} when $|A|+|B|>p(G)+2+\varepsilon(B)$.

\begin{rem}
Let $m=2q$, where $q\geqslant4$ is even. As in Lev's example \cite[p.~186]{Lev3}, put
$$A=\{0,1\}+\{0,q\}=\{0,1,q,q+1\}.$$
Let $B=A\setminus\{q\}=\{0,1,q+1\}$.
Since $\gcd(q+1,2q)=1$ and $2\cdot B=\{0,2\}$, we have $\varepsilon(B)=1$.
Noting that
$$A\mathbin{\widehat{+}}B=2^{\wedge}A=\{1,q,q+1,q+2\},$$
we have $|A\mathbin{\widehat{+}}B|=|A|+|B|-3$.
Thus $\varepsilon(B)$ in Theorem \ref{thm:main} cannot be omitted.
\end{rem}

Note that Theorem \ref{thm:main} is equivalent to
$$|A\mathbin{\widehat{+}}B|\geqslant\min\{m,|A|+|B|-2\}-\varepsilon(B)$$
under the same hypotheses. Indeed, the two lower bounds differ only if
$\varepsilon(B)=1$ and $|A|+|B|\geqslant m+3$. In this case, for any $z\in\mathbb Z_m$,
$$|A\cap(z-B)|\geqslant |A|+|B|-m\geqslant3.$$
Since $2x=z$ has at most two solutions in $\mathbb Z_m$, we have $A\mathbin{\widehat{+}}B=\mathbb Z_m$.

Let $m\geqslant2$ and let $A,B\subseteq\mathbb Z_m$ be nonempty. Put
$$N=|\{a\in A\cap B:2a\notin A\mathbin{\widehat{+}}B\}|.$$
Let $\zeta$ be a primitive $m$-th root of unity. Then
$$\{\zeta^z:z\in A\mathbin{\widehat{+}}B\}=
\{\zeta^a\zeta^b:a\in A,\ b\in B,\ \zeta^a\neq\zeta^b\}.$$
For $N>0$, the proof of Petrov's theorem \cite[Theorem 8 in the arXiv version]{Petrov} gives
$$|A\mathbin{\widehat{+}}B|\geqslant |A|+|B|-2-\lfloor N/2\rfloor.$$
Thus we obtain the bound in Theorem \ref{thm:main} if $1\leqslant N\leqslant1+2\varepsilon(B)$.
If $N=0$, then $A\mathbin{\widehat{+}}B=A+B$ and the bound follows from Theorem \ref{thm:Chowla} when $B$ satisfies Chowla's condition.

Let $A,B\subseteq\mathbb Z_m$ be nonempty and let $B$ satisfy Chowla's condition.
For $t\in\mathbb Z_m$, we have
$$(A-t)\mathbin{\widehat{+}}(B-t)=(A\mathbin{\widehat{+}}B)-2t,\qquad
\varepsilon(B-t)=\varepsilon(B).$$
Thus we may assume that $b_0=0$.

Write $\mathbf{1}_{A=B}=1$ if $A=B$ and $\mathbf{1}_{A=B}=0$ otherwise.
For the induction on odd $m$, we shall use the following inequality in subgroups and quotient groups of smaller order.
\begin{equation}\label{eq:odd}
|A\mathbin{\widehat{+}}B|\geqslant\min\{n,|A|+|B|-2-\mathbf{1}_{A=B}\},
\end{equation}
where $n\geqslant3$ is odd, $A,B\subseteq\mathbb Z_n$ are nonempty and $B$ satisfies Chowla's condition.
For prime $n$, \eqref{eq:odd} follows from Theorem \ref{thm:prime} and the Erd\H{o}s--Heilbronn theorem.

Some preliminary results are given in Section \ref{sec:prelim}.
In Section \ref{sec:relations}, we study additive relations among coset representatives.
Let $m$ be odd and composite and let $A\neq B$. In Section \ref{sec:prime}, we prove Theorem \ref{thm:main} if the elements of $B$ are pairwise incongruent modulo some prime divisor of $m$.
Let $H$ be a subgroup of $\mathbb Z_m$ with $1<|H|<m$. In Section \ref{sec:fibres}, assuming \eqref{eq:odd} in $H$ and $\mathbb Z_m/H$, we estimate $|(A\mathbin{\widehat{+}}B)\cap(x+H)|$ for $x\in\mathbb Z_m$.
The proof of Theorem \ref{thm:main} is given in Section \ref{sec:proofs}.

\section{Preliminaries}\label{sec:prelim}
For a nonempty subset $T$ of an abelian group $G$, let
$$\operatorname{Stab}(T)=\{x\in G:T+x=T\}$$
be the stabilizer of $T$.

\begin{lem}[Kneser's theorem, \cite{Kneser}]\label{lem:Kneser}
Let $A$ and $B$ be two finite nonempty subsets of an abelian group $G$ and let $H=\operatorname{Stab}(A+B)$. Then
$$|A+B|\geqslant|A+H|+|B+H|-|H|.$$
\end{lem}

Let $d$ generate $\mathbb Z_m$ and let $I\subseteq\mathbb Z_m$ with $1\leqslant |I|=r<m$. Then
\begin{equation}\label{eq:one-step}
|(I+d)\setminus I|=1\quad\Longleftrightarrow\quad
I=\{x+id:0\leqslant i<r\}\ \text{for some }x\in\mathbb Z_m.
\end{equation}
Indeed, if $|(I+d)\setminus I|=1$, write $I\setminus(I+d)=\{x\}$.
Then $y-d\in I$ for all $y\in I\setminus\{x\}$.
Thus $x+id\in I$, $0\leqslant i<m$, implies $x+jd\in I$ for all $0\leqslant j\leqslant i$.
Conversely, if $I=\{x+id:0\leqslant i<r\}$, then $(I+d)\setminus I=\{x+rd\}$.
For such $I$ and $1\leqslant t\leqslant m-1$,
\begin{equation}\label{eq:interval}
|I\cap(I+td)|=\max\{0,r-t\}+\max\{0,r+t-m\}.
\end{equation}
Thus, for $2\leqslant r\leqslant m-2$, we have $|I\cap(I+td)|=r-1$ if and only if $t=1$ or $t=m-1$.

Let $A$ and $B$ be distinct nonempty subsets of $\mathbb Z_m$ and let $B$ satisfy Chowla's condition with $b_0=0$.
For $|B|\leqslant2$, we have
\begin{equation}\label{eq:two}
 |A\mathbin{\widehat{+}}B|\geqslant |A|+|B|-2.
\end{equation}
In fact, $A\setminus\{0\}\subseteq A\mathbin{\widehat{+}}B$. Let $B=\{0,b\}$.
If $|A\mathbin{\widehat{+}}B|\leqslant |A|-1$, then $0,b\in A$ and
$$A\setminus\{0\}=A\mathbin{\widehat{+}}B=(A\setminus\{b\})+b.$$
Since $\gcd(b,m)=1$ and $A\neq B$, take the least $i$ with $2\leqslant i\leqslant m-1$ and $ib\in A$.
Then $(i-1)b\in A\setminus\{b\}$, a contradiction.

The first assertion of the following lemma is a special case of a theorem of Guo \cite{Guo}.

\begin{lem}\label{lem:boundary}
Let $m\geqslant3$ be odd and let $A,B\subseteq\mathbb Z_m$ with $|A|+|B|=m+1$. Then
$$|A\mathbin{\widehat{+}}B|\geqslant m-2.$$
Moreover, if $B$ satisfies Chowla's condition and $A\neq B$, then
$$|A\mathbin{\widehat{+}}B|\geqslant m-1.$$
\end{lem}
\begin{proof}
Write $G=\mathbb Z_m$ and $S=A\mathbin{\widehat{+}}B$. Suppose that $|G\setminus S|\geqslant2$.
For $2x\in G\setminus S$, we have
$$1=|A|+|B|-m\leqslant|A\cap(2x-B)|\leqslant1.$$
Thus $A\cap(2x-B)=\{x\}$ and
\begin{equation}\label{eq:boundary}
G\setminus A=2x-(B\setminus\{x\}).
\end{equation}
Let $2b,2c\in G\setminus S$ with $b\neq c$. Put $t=2(c-b)$, $H=\langle t\rangle$ and $h=|H|$. By \eqref{eq:boundary},
$$(B\setminus\{b\})+t=B\setminus\{c\}.$$
Since $c-b\in H$ and $b+t\neq c$, we have
$$B\setminus(B+t)=\{c\},\qquad (B+t)\setminus B=\{b+t\}.$$
Put $I=B\cap(b+H)$. Then $(B\setminus I)+H=B\setminus I$.
Since $c+(h-1)t/2=b$, by \eqref{eq:one-step}, we have
$$I=\{c+it:0\leqslant i\leqslant(h-1)/2\}.$$
By \eqref{eq:boundary},
$$(b+H)\setminus A=2b-(I\setminus\{b\})=(b+H)\setminus I.$$
Hence $A\cap(b+H)=I$.

Let $2x\in G\setminus S$. By \eqref{eq:boundary},
$$B\setminus\{x\}=2(x-b)+(B\setminus\{b\}).$$
If $x\notin b+H$, then
$$|(B\setminus\{x\})\cap(b+H)|=(h+1)/2,$$
whereas $|(B\setminus\{b\})\cap(y+H)|\in\{0,(h-1)/2,h\}$ for all $y\in G$, a contradiction.
Thus $G\setminus S\subseteq2b+H$. Since
$$\{2c+it:1\leqslant i\leqslant h-2\}=2^{\wedge}I\subseteq S\cap(2b+H),$$
we have $|G\setminus S|\leqslant2$.

Let $B$ satisfy Chowla's condition. If $H\neq G$, then $B\cap(b_0+H)=\{b_0\}$, whereas
$$|B\cap(y+H)|\in\{0,(h+1)/2,h\}\quad(y\in G).$$
Since $h\geqslant3$, we have $H=G$ and hence $A=I=B$.

This completes the proof of Lemma \ref{lem:boundary}.
\end{proof}

\begin{pro}\label{pro:universal}
Let $m$ be odd and composite and let $q$ be its least prime divisor.
For all nonempty sets $A,B\subseteq\mathbb Z_m$,
$$|A\mathbin{\widehat{+}}B|\geqslant\min\{m,|A|+|B|-m/q\}.$$
\end{pro}
\begin{proof}
Write $m=np$, where $p$ is the largest prime divisor of $m$, and put $d=n/q$.
Let $S=A\mathbin{\widehat{+}}B$ and, for $j\in\mathbb Z_n$, put
$$A_j=\{x\in A:x\equiv j\pmod n\}.$$
Define $B_j$ and $S_j$ similarly. Write
$$a_j=|A_j|,\quad b_j=|B_j|,\quad s_j=|S_j|,\quad
a=\max_j a_j,\quad b=\max_j b_j,\quad u=\min_j s_j.$$
We may assume that $a\geqslant b$ and $u<p$. Let $s_z=u$ and $v=z/2$ in $\mathbb Z_n$.
Let $a_i b_j>0$, $x_0\in A_i$ and $y_0\in B_j$.
For $i\neq j$, apply Theorem \ref{thm:Chowla} to $A_i-x_0$ and $B_j-y_0$ in $n\mathbb Z_m\simeq\mathbb Z_p$.
For $i=j$, apply \eqref{eq:odd} for $\mathbb Z_p$ to $A_j-y_0$ and $B_j-y_0$. Thus
\begin{equation}\label{eq:prime-fibres}
s_{i+j}\geqslant\min\{p,a_i+b_j-1-\mathbf{1}_{i=j}-\mathbf{1}_{A_i=B_j}\}.
\end{equation}
Also $s_{i+j}\geqslant\max\{a_i,b_j\}-\mathbf{1}_{i=j}$.

Suppose that $a\leqslant u+1$. Put $t=|A|+|B|-(u+1)n$.
Since $pd\geqslant n$ and $|S|\geqslant un$, we may assume that $t\geqslant1$.
By \eqref{eq:prime-fibres} and $b\leqslant a\leqslant u+1$,
$$a_i+b_{z-i}\leqslant u+1\quad(i\neq v),\qquad
a_v+b_v\leqslant u+2+\mathbf{1}_{A_v=B_v}.$$
Thus $t\leqslant2$. If $t=2$, then $2a_v=a_v+b_v=u+3$. Hence $u$ is odd and $p\geqslant u+2$.
Thus $p\geqslant u+t$. If $s_{z+1}=p$ or $s_{z-1}=p$, then $|S|\geqslant un+t$.
Otherwise, for $(i,j)=(v+1,v),(v,v-1)$ with $a_i b_j=0$,
we have $a_i+b_j-1\leqslant u\leqslant s_{i+j}$.
Thus by \eqref{eq:prime-fibres},
$$\begin{aligned}
s_{z+1}+s_{z-1}
&\geqslant a_{v+1}+b_v-1+a_v+b_{v-1}-1\\
&=|A|+|B|-\sum_{i\neq v,v+1}(a_i+b_{z-i})-2\\
&\geqslant (u+1)n+t-(n-2)(u+1)-2=2u+t.
\end{aligned}$$
Since $z+1\neq z-1$, in both cases
$$|S|\geqslant un+t=|A|+|B|-n\geqslant|A|+|B|-pd.$$

Let $a\geqslant u+2$ and $a_x=a$. Put
$$X_i=\{j:a_j\geqslant i\},\quad Y=\{j:b_j\geqslant1\},\quad M_i=\{j:s_j\geqslant i\}.$$
For $u<i\leqslant a$, by \eqref{eq:prime-fibres},
$$X_i\cap(z-Y)\subseteq\{v\},\qquad |X_i|+|Y|\leqslant n+1.$$
Since $d$ is the largest proper divisor of $n$, by Lemma \ref{lem:Kneser},
$$|X_i+Y|\geqslant\min\{n,|X_i|+|Y|-d\}=|X_i|+|Y|-d.$$
For $j\in Y$, put
$$e_j=\mathbf{1}_{j\neq x}\max\{0,a_j-\max\{u,s_{2j}\}\}.$$
Since $s_{2j}\geqslant a_j-1$, we have $e_j\leqslant1$.
By \eqref{eq:prime-fibres}, $e_j=0$ if $b_j\geqslant3$ and
$$(X_i+Y)\setminus((x+Y)\cup M_i)
\subseteq\{2j:j\in Y\setminus\{x\},\ s_{2j}<i\leqslant a_j\}.$$
Hence
$$\begin{aligned}
\sum_{w\notin x+Y}s_w
&\geqslant u(n-|Y|)+\sum_{i=u+1}^a|M_i\setminus(x+Y)|\\
&\geqslant u(n-|Y|)+\sum_{i=u+1}^a(|X_i|-d)-\sum_{j\in Y}e_j.
\end{aligned}$$
For $j\in Y$, put $c_j=\min\{u,a_{z-j}\}$ and $g_j=s_{x+j}-b_j$.
Since
$$|A|=\sum_w\min\{u,a_w\}+\sum_{i=u+1}^a|X_i|
\leqslant u(n-|Y|)+\sum_{j\in Y}c_j+\sum_{i=u+1}^a|X_i|,$$
we have
\begin{equation}\label{eq:universalbudget}
 |S|-|A|-|B|\geqslant -(a-u)d+\sum_{j\in Y}(g_j-c_j-e_j).
\end{equation}

For $j\in Y\setminus\{v\}$, by \eqref{eq:prime-fibres},
$c_j\leqslant\max\{0,u+1-b_j\}$.
If $j\neq x$, then $c_j+e_j\leqslant u+1\leqslant a-1$ and
$$c_j+e_j+b_j\leqslant\max\{b_j+e_j,u+1+e_j\}\leqslant p.$$
Hence $g_j\geqslant\min\{a-1,p-b_j\}\geqslant c_j+e_j$.
If $x\in Y$, then $s_{2x}\geqslant a-1>u$, so $x\neq v$.
For $b_x=1$, we have $g_x\geqslant a-2\geqslant c_x$.
For $b_x\geqslant2$, we have $c_x\leqslant\max\{0,u-1\}$ and
$$g_x\geqslant\min\{p-b_x,a-3\}\geqslant c_x-\mathbf{1}_{a=2}.$$

If $v\in Y$, then $v\neq x$ and $g_v\geqslant\min\{a-1,p-b_v\}$.
If $c_v=0$, then $g_v\geqslant e_v$ since $e_v=0$ for $b_v\geqslant3$.
If $c_v>0$, then $a_v+b_v\leqslant u+3$ by \eqref{eq:prime-fibres}.
Since $b_v+e_v\leqslant3$ for $e_v=1$, we have
$$c_v+e_v+b_v\leqslant u+3\leqslant p+1.$$
Thus $g_v\geqslant c_v+e_v-\mathbf{1}_{u\geqslant1}$.
Since $\mathbf{1}_{a=2}+\mathbf{1}_{u\geqslant1}\leqslant p-a+u$, by \eqref{eq:universalbudget},
$$|S|-|A|-|B|\geqslant -(a-u)d-\mathbf{1}_{a=2}-\mathbf{1}_{u\geqslant1}
\geqslant-pd=-m/q.$$

This completes the proof of Proposition \ref{pro:universal}.
\end{proof}

\begin{lem}\label{lem:twoslopes}
Let $m$ be odd and composite and let $q$ be its least prime divisor.
For nonempty sets $A,B\subseteq\mathbb Z_m$, put
$$S=\{x-y:x\in A,\ y\in B,\ x\neq2y,\ y\neq2x\}.$$
Then $|S|\geqslant\min\{m,|A|+|B|-2m/q\}$.
\end{lem}
\begin{proof}
Write $k=|A|$ and $\ell=|B|$. Since $|S|\geqslant\max\{k,\ell\}-2$, we may assume that
$$\min\{k,\ell\}\geqslant2m/q-1.$$
We may assume that $S\neq\mathbb Z_m$. Take $z\in\mathbb Z_m\setminus S$. Then
$$A\cap(z+B)\subseteq\{2z,-z\},\qquad k+\ell\leqslant m+2.$$

Let $q=3$. Then $4m/3-2\leqslant m+2$, so $m=9$.
We may assume that $k\leqslant\ell$. Thus $k=5$ and $5\leqslant\ell\leqslant6$.
Suppose that $|S|<k+\ell-6=\ell-1$.
Since $x-(B\setminus\{2x,x/2\})\subseteq S$ for each $x\in A$,
we have $2x\neq x/2$ and $\{2x,x/2\}\subseteq B$.
Thus $A\subseteq\mathbb Z_9^\times$. If $\ell=5$, then $2\cdot A=B$ and $2\cdot B=A$.
Hence $4\cdot A=A$, which is impossible since $|\{x,4x,7x\}|=3$ for all $x\in\mathbb Z_9^\times$ and $4^3\equiv1\pmod9$.
Thus $B=\mathbb Z_9^\times$.
For $i=1,2$, take $x_i\in A\cap(i+3\mathbb Z_9)$. Then
$$3\mathbb Z_9=x_i-(i+3\mathbb Z_9)\subseteq S$$
and
$$|S\cap(2i+3\mathbb Z_9)|\geqslant |(-i+3\mathbb Z_9)\setminus\{2x_i,x_i/2\}|\geqslant1.$$
Hence $|S|\geqslant5$, a contradiction.

Let $q\geqslant5$. Write $m=np$, where $p$ is the largest prime divisor of $m$, and put $d=n/q$.
Use the notation in the proof of Proposition \ref{pro:universal} with $S$ as in the present lemma.
We may assume that $a\geqslant b$ and $u<p$. Let $s_z=u$ and put
$$r_{ij}=\mathbf{1}_{i=2j}+\mathbf{1}_{j=2i}\qquad(i,j\in\mathbb Z_n).$$
We shall prove that for $a_i b_j>0$,
\begin{equation}\label{eq:slopebasic}
 s_{i-j}\geqslant\min\{p,a_i+b_j-1-2r_{ij}\},\qquad
 s_{i-j}\geqslant\max\{a_i,b_j\}-r_{ij}.
\end{equation}
Let $a_i=s$, $b_j=t$ and $r_{ij}=r$. Take $x_0\in A_i$ and $y_0\in B_j$.
Write $A_i=\{x_0+nx:x\in E\}$ and $B_j=\{y_0+ny:y\in F\}$, where $E,F\subseteq\mathbb Z_p$.
Let $L(x,y)$ be the product in $\mathbb F_p[x,y]$ of the factors
$$
\begin{array}{ll}
 x-2y+(x_0-2y_0)/n & \text{if }i=2j,\\
 2x-y+(2x_0-y_0)/n & \text{if }j=2i.
\end{array}
$$
For $r=0$ take $L=1$. Put $T=\{x-y:x\in E,\ y\in F,\ L(x,y)\neq0\}$. Then $\{x_0-y_0+nt:t\in T\}\subseteq S_{i-j}$.
Fixing $x\in E$ or $y\in F$ gives $|T|\geqslant\max\{s,t\}-r$.
For $r=0$, by Theorem \ref{thm:Chowla}, $|T|=|E-F|\geqslant\min\{p,s+t-1\}$.
Let $r\geqslant1$. If $w\notin T$, then
$$s+t-p\leqslant|E\cap(w+F)|\leqslant|\{x\in\mathbb F_p:L(x,x-w)=0\}|\leqslant r.$$
Thus we may assume that $s+t\leqslant p+r$ and $\min\{s,t\}\geqslant r+1$.

Put $D=s+t-2-2r$. Suppose that $|T|\leqslant D$.
Let $P$ be a monic polynomial of degree $D$ vanishing on $T$.
Then $L(x,y)P(x-y)=0$ for all $(x,y)\in E\times F$.
For $s-1-r\leqslant i'\leqslant s-1$, put $j'=D+r-i'$.
Take $E'\subseteq E$ and $F'\subseteq F$ with $|E'|=i'+1$ and $|F'|=j'+1$.
By interpolation on $E'\times F'$,
$$[x^{i'}y^{j'}]L(x,y)P(x-y)=0.$$
Since $0\leqslant D<p$, multiplying this coefficient by $(-1)^{j'}i'!j'!/D!$, we obtain
$$
\begin{cases}
i'+2j', & r=1,\ i=2j,\\
2i'+j', & r=1,\ j=2i,\\
2i'(i'-1)+5i'j'+2j'(j'-1), & r=2.
\end{cases}
$$
Substituting $j'=D+r-i'$, we have a polynomial in $i'$ of degree $r$ with $r+1$ distinct zeros, a contradiction.
This proves \eqref{eq:slopebasic}.

Since $\gcd(6,n)=1$, we have
$$\sum_i r_{ij}=\sum_j r_{ij}=\sum_j r_{z+j,j}=2,\qquad r_{ij}=2\ \Longleftrightarrow\ i=j=0.$$
Take $x$ with $a_x=a$. Suppose first that $a\leqslant u+2$.
By \eqref{eq:slopebasic},
$$a_{z+j}+b_j\leqslant
\begin{cases}
u+1+2r_{z+j,j}, & a_{z+j}b_j>0,\\
a, & a_{z+j}b_j=0.
\end{cases}$$
If $a\leqslant u+1$, then
$$k+\ell\leqslant(u+1)n+4\leqslant un+2pd\leqslant|S|+2pd.$$
Let $a=u+2$. Then
$$k+\ell\leqslant(u+2)n+\sum_j\max\{0,2r_{z+j,j}-1\}\leqslant(u+2)n+3.$$
By \eqref{eq:slopebasic},
$$|S|-un\geqslant\sum_{j\in Y}(s_{x-j}-u)\geqslant2|Y|-2.$$
Since $2pd-1\leqslant\ell\leqslant a|Y|\leqslant p|Y|$, we have $|Y|\geqslant2$.
If $|Y|=2$, then $a=p$ and $k+\ell\leqslant m+2=(u+2)n+2$.
Thus in both cases $k+\ell\leqslant|S|+2n\leqslant|S|+2pd$.

Let $a\geqslant u+3$. For $u<i\leqslant a$, by \eqref{eq:slopebasic},
$$X_i\cap(z+Y)\subseteq\{z+j:r_{z+j,j}\geqslant i-u\}.$$
Thus $|X_i|+|Y|\leqslant n+1+\mathbf{1}_{i=u+1}$.
By Lemma \ref{lem:Kneser},
$$|(X_i-Y)\setminus(x-Y)|\geqslant\min\{n-|Y|,|X_i|-d\}
\geqslant|X_i|-d-\mathbf{1}_{i=u+1}.$$
For $j\in Y$, put
$$
 e_j=\sum_{w\neq x}\max\{0,a_w-\max\{u,s_{w-j}\}\},\quad
 c_j=\min\{u,a_{z+j}\},\quad G_j=\min\{a-1,p-b_j\}.
$$
Since
$$(X_i-Y)\setminus((x-Y)\cup M_i)
\subseteq\{w-j:w\neq x,\ j\in Y,\ s_{w-j}<i\leqslant a_w\},$$
we have
$$\begin{aligned}
\sum_{w\notin x-Y}s_w
&\geqslant u(n-|Y|)+\sum_{i=u+1}^a|M_i\setminus(x-Y)|\\
&\geqslant u(n-|Y|)+\sum_{i=u+1}^a(|X_i|-d)-1-\sum_{j\in Y}e_j.
\end{aligned}$$
By \eqref{eq:slopebasic}, $s_{x-j}\geqslant b_j+G_j-2r_{xj}$.
If $a=p$, then $s_{x-j}\geqslant p-r_{xj}=b_j+G_j-r_{xj}$.
Hence
$$\sum_{j\in Y}s_{x-j}\geqslant\ell+\sum_{j\in Y}G_j-2-2\mathbf{1}_{a<p}.$$
Since $k\leqslant u(n-|Y|)+\sum_{j\in Y}c_j+\sum_{i=u+1}^a|X_i|$, we obtain
\begin{equation}\label{eq:slopebudget}
 |S|-k-\ell\geqslant-(a-u)d-3-2\mathbf{1}_{a<p}+\sum_{j\in Y}(G_j-c_j-e_j).
\end{equation}

Let $j\in Y$. By \eqref{eq:slopebasic},
$$e_j\leqslant\sum_w r_{wj}=2,\qquad
e_j\leqslant\sum_w\max\{0,1+2r_{wj}-b_j\}.$$
If $e_j>0$, then $b_j\leqslant2$ for $j\neq0$ and $b_j+e_j\leqslant5$ for $j=0$.
Hence $e_j\leqslant p-b_j$ and $c_j+e_j\leqslant u+2\leqslant a-1$.
If $c_j=0$, then $G_j\geqslant e_j$.
Let $c_j>0$ and put $r=r_{z+j,j}$. By \eqref{eq:slopebasic},
$$c_j+b_j\leqslant u+1+2r.$$
If $r=0$ or $e_j=0$, then $r+e_j\leqslant2$, so
$$c_j+b_j+e_j\leqslant u+3+r\leqslant p+r.$$
If $r\geqslant1$ and $e_j>0$, then $b_j+e_j\leqslant3+r$ since $j=0$ if and only if $r=2$.
Hence $c_j+b_j+e_j\leqslant u+3+r\leqslant p+r$.
Thus
$$G_j\geqslant c_j+e_j-r_{z+j,j}\mathbf{1}_{u\geqslant1}.$$
Since $\mathbf{1}_{a<p}+\mathbf{1}_{u\geqslant1}\leqslant\min\{2,p-a+u\}$ and $pd\geqslant5$, by \eqref{eq:slopebudget},
$$\begin{aligned}
 |S|-k-\ell
 &\geqslant-(a-u)d-3-2\mathbf{1}_{a<p}-2\mathbf{1}_{u\geqslant1}\\
 &\geqslant-pd-5\geqslant-2pd=-2m/q .
\end{aligned}$$

This completes the proof of Lemma \ref{lem:twoslopes}.
\end{proof}

\section{Additive relations among coset representatives}\label{sec:relations}
Let $m=nh$, $n,h>1$ and let $\pi:\mathbb Z_m\longrightarrow\mathbb Z_n$ be reduction modulo $n$.
For $U\subseteq\mathbb Z_n$, a map $f:U\longrightarrow\mathbb Z_m$ is called a section of $\pi$ on $U$ if $\pi(f(x))=x$ for all $x\in U$. Write $f_x=f(x)$.

\begin{lem}\label{lem:unrestricted}
Let $d$ be the largest proper divisor of $n$ and let $E,D,J\subseteq\mathbb Z_n$ with
$$|E|+|D|+|J|>2n+d.$$
Suppose that $\alpha,\beta,\sigma$ are sections of $\pi$ on $E,D,J$, respectively, and
$$\alpha_x+\beta_y=\sigma_{x+y}\quad (x\in E,\ y\in D,\ x+y\in J).$$
Then each of $\alpha(E),\beta(D),\sigma(J)$ is contained in a coset of the subgroup of order $n$.
\end{lem}
\begin{proof}
Write $E,D,-J$ as $P,Q,R$ with $|P|\geqslant|Q|\geqslant|R|$.
Denote the corresponding sections by $f^P,f^Q,f^R$, where the section on $-J$ is $x\mapsto-\sigma_{-x}$. Then
\begin{equation}\label{eq:zero-sections}
 f^P_x+f^Q_y+f^R_z=0\quad (x\in P,\ y\in Q,\ z\in R,\ x+y+z=0).
\end{equation}
For $t\in\mathbb Z_n$, put $P_t=P\cap(P-t)$ and $Q_t=Q\cap(Q-t)$.
By \eqref{eq:zero-sections},
$$f^P_{x+t}-f^P_x=f^Q_{y+t}-f^Q_y
\quad(x\in P_t,\ y\in Q_t,\ -x-y-t\in R).$$
Since $2|Q|>n+d$, we have $Q_t\neq\emptyset$. Take $y_0\in Q_t$ and put $c=f^Q_{y_0+t}-f^Q_{y_0}$.
Write
$$P'=\{x\in P_t:f^P_{x+t}-f^P_x=c\},\qquad
 Q'=\{y\in Q_t:f^Q_{y+t}-f^Q_y=c\}.$$
For any $y\in Q_t$,
$$|P_t\cap(-y-t-R)|\geqslant2|P|+|R|-2n>0.$$
Thus $P'\neq\emptyset$. If $Q'\neq Q_t$, then $P'\neq P_t$ and
$$\big((P'+(Q_t\setminus Q'))\cup((P_t\setminus P')+Q')\big)\cap(-t-R)=\emptyset.$$
By Lemma \ref{lem:Kneser},
$$2(n-|R|)\geqslant |P_t|+|Q_t|-2d
 \geqslant 2|P|+2|Q|-2n-2d,$$
a contradiction. Hence $Q'=Q_t$.

Put $L=f^Q(Q)-f^Q(Q)$ and $H=\operatorname{Stab}(L)$.
Since $|L\cap\pi^{-1}(t)|=1$ for all $t\in\mathbb Z_n$, we have $|L|=n$.
By Lemma \ref{lem:Kneser}, $|H|\geqslant2|Q|-n>d$.
Since $|H|\mid n$ and $0\in L$, we have $|H|=n$ and $L=H$.

For any $z,z'\in R$, we have
$$|P\cap(-z-Q)\cap(-z'-Q)|\geqslant|P|+2|Q|-2n>0.$$
Taking $x$ in this intersection, by \eqref{eq:zero-sections} we have
$$f^R_z-f^R_{z'}=f^Q_{-x-z'}-f^Q_{-x-z}\in H.$$
Since $|Q|+|R|>n$, by \eqref{eq:zero-sections} we have
$f^P(P)\subseteq-f^Q(Q)-f^R(R)$.

This completes the proof of Lemma \ref{lem:unrestricted}.
\end{proof}

\begin{lem}\label{lem:moments}
Let $n\geqslant5$ be prime and let $E\subsetneq D\subseteq\mathbb F_n$, $J\subseteq\mathbb F_n$ with
$|E|+|D|+|J|=2n+3$. For $w\in E$ with $2w\in J$, put
$$P=(\mathbb F_n\setminus E)-w,\quad Q=(\mathbb F_n\setminus D)-w,\quad
 R=(\mathbb F_n\setminus J)-2w,$$
$$X=\mathbb F_n\setminus(P\cup R\cup\{0\}),\qquad
 Y=\mathbb F_n\setminus(Q\cup R\cup\{0\}).$$
Then there are at most two such $w$ satisfying
\begin{equation}\label{eq:mom-row}
 \{x-y:x\in X,\ y\in Y,\ x\neq2y,\ y\neq2x\}
 \subseteq P\cup(-Q)\cup\{0\}.
\end{equation}
\end{lem}
\begin{proof}
Suppose that \eqref{eq:mom-row} holds for at least three distinct $w$.
Put $s=1+|Q|$, $t=1+|P|$, $N=s+t$ and $M=st$. Then
$$1\leqslant s<t,\qquad 3\leqslant N\leqslant n-1,\qquad |R|=n-1-N.$$
For $U\subseteq\mathbb F_n$, write
$$b_U=\sum_{x\in U}x,\qquad d_U=\sum_{x\in U}x^2,\qquad
 F_U(z)=\prod_{x\in U}(z-x).$$
Put
$$B_X=-b_P-b_R,\quad D_X=-d_P-d_R,\quad B_Y=-b_Q-b_R,\quad D_Y=-d_Q-d_R.$$
For $f\in\mathbb F_n[z]$, write
$$
 \mathcal L_X(f)=-\sum_{x\in\mathbb F_n} f(x)xF_P(x)F_R(x),\qquad
 \mathcal L_Y(f)=-\sum_{y\in\mathbb F_n} f(y)yF_Q(y)F_R(y).
$$
Since $\deg(zF_PF_R)=n-1-s$ and $n+1<2(n-1)$, for $0\leqslant i\leqslant s+2$ we have
\begin{equation}\label{eq:mom-L}
 \mathcal L_X(z^i)=[z^{n-1-i}]zF_P(z)F_R(z)
 =\begin{cases}
 0,&i<s,\\
 1,&i=s,\\
 B_X,&i=s+1,\\
 (B_X^2+D_X)/2,&i=s+2.
 \end{cases}
\end{equation}
Similarly, \eqref{eq:mom-L} holds with $Y,t$ in place of $X,s$, respectively.

Put
$$K=(x-2y)(2x-y)(x-y)F_P(x-y)F_{-Q}(x-y).$$
By \eqref{eq:mom-row}, $K=0$ on $X\times Y$. Thus
$$(\mathcal L_X\otimes\mathcal L_Y)(x^iy^kK)=0\qquad (i,k\geqslant0,\ i+k\leqslant1).$$
Since $\deg_{x,y,w}K=N+1$, for $a,b\geqslant0$ we have
$$\deg_w\big([x^{s+a}y^{t+b}]x^iy^k K\big)\leqslant 1+i+k-a-b.$$
By \eqref{eq:mom-L}, for $a+b\leqslant 2$,
$$\deg_w\big(\mathcal L_X(z^{s+a})\mathcal L_Y(z^{t+b})\big)\leqslant a+b.$$
Thus $(\mathcal L_X\otimes\mathcal L_Y)(x^iy^kK)$ has degree at most $1+i+k$ in $w$.
Since it has at least three distinct zeros, we have
\begin{equation}\label{eq:mom-coeff}
 [w^{1+i+k}](\mathcal L_X\otimes\mathcal L_Y)(x^iy^kK)=0
 \qquad(i,k\geqslant0,\ i+k\leqslant1).
\end{equation}

Write
$$
 L_i(d)=[x^iy^{d+2-i}](x-2y)(2x-y)(x-y)^d
 =(-1)^{d-i}\left(2\binom{d+2}i+\binom d{i-1}\right),
$$
where $\binom dj=0$ if $j<0$ or $j>d$.
Let $l=-2s-t-3$ and $j=-2t-s-3$. Then
$$[w]B_X=l,\qquad [w]B_Y=j,\qquad [w](b_Q-b_P)=t-s.$$
By \eqref{eq:mom-L} and \eqref{eq:mom-coeff} applied to $K$, we have
$$L_{s+1}(N-1)l+L_s(N-1)j+L_s(N-2)(t-s)=0.$$
Multiplying both sides by
$$\frac{N(N-1)(s+1)(t+1)}{(-1)^t\binom Ns(t-s)},$$
we obtain
\begin{equation}\label{eq:mom-G}
 G(N,M)=\big((N-3)(N-1)+M\big)(M+N+1)-2N(N-1)(N+1)(N+2)=0.
\end{equation}

Put
$$u=[w^2](B_X^2+D_X)=l^2+3t+4s+5,\qquad
 v=[w^2](B_Y^2+D_Y)=j^2+3s+4t+5.$$
Since
$$[w^2]\big((b_P-b_Q)^2-d_P-d_Q\big)=(t-s)^2-N+2,$$
by \eqref{eq:mom-L} and \eqref{eq:mom-coeff},
$$\begin{aligned}
 C(s,t)={}&2[w^2](\mathcal L_X\otimes\mathcal L_Y)(xK)\\
 ={}&L_{s+1}(N-1)u+2L_s(N-1)lj+L_{s-1}(N-1)v\\
 &+2(t-s)\big(L_s(N-2)l+L_{s-1}(N-2)j\big)\\
 &+\big((t-s)^2-N+2\big)L_{s-1}(N-3)=0.
\end{aligned}$$
Interchanging $x,y$ and $P,Q$ multiplies $K$ by $(-1)^{N-1}$.
By \eqref{eq:mom-coeff} applied to $yK$, we have $C(t,s)=0$.

For each $\binom{N+i}{s+r}$ occurring in $C(s,t)$, we have the integer identity we have
$$\begin{aligned}
 &N(N-1)(N-2)(s+1)(t+1)(t+2)\binom{N+i}{s+r}\\
 &\qquad=\binom Ns\prod_{k=-2}^{i}(N+k)\prod_{k=r+1}^{1}(s+k)\prod_{k=i-r+1}^{2}(t+k).
\end{aligned}$$
Since $N<n$, we have $\binom Ns\neq0$ in $\mathbb F_n$. Write $t=N-s$. Reducing first modulo $s^2-Ns+M$ and then modulo $G(N,M)$, we obtain
$$
 \frac{N(N-1)(N-2)(s+1)(t+1)(t+2)}{(-1)^t\binom Ns}C(s,t)
 \equiv 3(N-1)\big(a+bM+s(c+dM)\big),
$$
where
$$\begin{aligned}
 a&=(N+1)(110+3N+63N^2-38N^3+4N^4-38N^5),\\
 b&=110-189N+121N^2-49N^3+35N^4,\\
 c&=(N+1)(N-2)(35+54N+46N^2+9N^3),\\
 d&=-70+31N-28N^2-9N^3.
\end{aligned}$$
Since $C(s,t)=C(t,s)=0$, by \eqref{eq:mom-G} we have
$$a+bM+s(c+dM)=a+bM+t(c+dM)=0.$$
Thus $a+bM=c+dM=0$. Since $M\neq0$ and $\gcd(504,120)=24$, we have $N\neq-1$ as
$$a(-1)=c(-1)=0,\qquad b(-1)=504,\qquad d(-1)=-120.$$

Write $G=M^2+g_1M+g_0$. By \eqref{eq:mom-G},
$$ad-bc=0,\qquad c^2-cdg_1+d^2g_0=d^2G(N,M)=0.$$
Hence $N$ is a common root modulo $n$ of
$$F_1=\frac{ad-bc}{N(N+1)},\qquad F_2=\frac{c^2-cdg_1+d^2g_0}{3N(N+1)}.$$
We have
$$\begin{aligned}
 F_1={}&27N^7+489N^6+665N^5+2287N^4+4524N^3-1320N^2-8544N-2000,\\
 F_2={}&-81N^7-459N^6-935N^5-2709N^4-3128N^3+3792N^2+8368N+1680.
\end{aligned}$$
The determinant of the Sylvester matrix of $F_1,F_2$ is
$$-2^{51}3^{13}\cdot5\cdot17\cdot29^2\cdot439\cdot797^2\cdot125201.$$
Thus $n=5,17,29,439,797$ or $125201$. In $\mathbb F_n[N]$ we have
$\gcd(F_1,F_2)=N-N_0$, where
$$
\begin{array}{r|r|r|r|r|r}
 n&N_0& b(N_0)&M=-a(N_0)/b(N_0)&\Delta=N_0^2-4M&\Delta^{(n-1)/2}\\ \hline
 5&0&-&-&-&-\\
 17&2&-&-&-&-\\
 29&17&22&22&27&-1\\
 439&327&77&264&74&-1\\
 797&141&371&409&711&-1\\
 125201&73636&98691&3693&40816&-1
\end{array}
$$
Since $3\leqslant N<n$, we have $n\neq5,17$. Hence
$$-1=\Delta^{(n-1)/2}=(t-s)^{n-1}=1,$$
a contradiction.

This completes the proof of Lemma \ref{lem:moments}.
\end{proof}

\begin{lem}\label{lem:tri}
Let $n\geqslant5$ be odd and let $d$ be its largest proper divisor.
Let $U,V,J\subseteq\mathbb Z_n$ with $|U|+|V|+|J|\geqslant2n+d+2$.
Suppose that $\alpha,\beta,\sigma$ are sections of $\pi$ on $U,V,J$, respectively, and
$$\alpha_x+\beta_y=\sigma_{x+y}\quad(x\in U,\ y\in V,\ x+y\in J,\ x\neq y).$$
Then one of the following holds.

{\rm (i)} Each of $\alpha(U),\beta(V),\sigma(J)$ is contained in a coset of the subgroup of order $n$.

{\rm (ii)} $n$ is prime, $U=V$, $2|U|+|J|=2n+3$ and $\alpha_x-\beta_x$ is independent of $x\in U$. Moreover, there exist distinct $x,y\in U$ with $2x,2y\in J$ such that
$$\alpha_x+\beta_x-\sigma_{2x}=-(\alpha_y+\beta_y-\sigma_{2y})\neq0.$$
\end{lem}
\begin{proof}
Put $E=U\cap V$ and $D=U\cup V$. Then $|E|+|D|+|J|\geqslant2n+d+2$.
Take $x_0\in E$ and put
$$c=\alpha_{x_0}-\beta_{x_0},\qquad E_0=\{x\in E:\alpha_x-\beta_x=c\}.$$
If $x,y\in E$, $x\neq y$ and $x+y\in J$, then
$\alpha_x+\beta_y=\sigma_{x+y}=\alpha_y+\beta_x$.
Thus $(E_0+(E\setminus E_0))\cap J=\emptyset$.
If $E_0\neq E$, by Lemma \ref{lem:Kneser}, we have
$$n-|J|\geqslant |E_0+(E\setminus E_0)|\geqslant|E|-d\geqslant n+2-|J|,$$
a contradiction. Hence $E_0=E$.

Since $\pi(c)=0$, replacing $\alpha,\sigma$ by $\alpha-c,\sigma-c$, respectively,
we may assume that $\alpha_x=\beta_x$ for $x\in E$.
Write $f_x=\alpha_x$ for $x\in U$ and $f_x=\beta_x$ for $x\in V$. Then
\begin{equation}\label{eq:section-mixed}
 f_x+f_y=\sigma_{x+y}\quad (x\in E,\ y\in D,\ x+y\in J,\ x\neq y).
\end{equation}
For $w\in E$ with $2w\in J$, put $\delta_w=2f_w-\sigma_{2w}$.
If $\delta_w=0$ for all such $w$, then (i) follows from \eqref{eq:section-mixed} and Lemma \ref{lem:unrestricted}.

Suppose $\delta_{w_0}\neq0$ for some $w_0\in E$ with $2w_0\in J$.
Take $E'\subseteq E$ with
$$w_0\in E',\qquad |E'|=2n+d+2-|D|-|J|\geqslant d+2.$$
Put $W=\{w\in E':2w\in J,\ \delta_w\neq0\}$.
For $w\in W$, put
$$\begin{aligned}
 X&=((E'-w)\cap(J-2w))\setminus\{0\},\\
 Y&=((D-w)\cap(J-2w))\setminus\{0\},\\
 T&=((E'-w)\cap(w-D))\setminus\{0\}.
\end{aligned}$$
Then
$$|X|\geqslant n-|D|+d+1,\quad
  |Y|\geqslant n-|E'|+d+1,\quad
  |T|\geqslant n-|J|+d+1.$$
Hence $|X|+|Y|+|T|\geqslant n+2d+1$.

Let $x\in X$, $y\in Y$ and $t=x-y\in T$. By \eqref{eq:section-mixed},
$$f_w+f_{w+x}=\sigma_{2w+x},\quad
  f_w+f_{w+y}=\sigma_{2w+y},\quad
  f_{w+t}+f_{w-t}=\sigma_{2w}.$$
Thus
$$\delta_w=(\sigma_{2w+x}-f_{w+t}-f_{w+y})
           +(\sigma_{2w+y}-f_{w+x}-f_{w-t}).$$
By \eqref{eq:section-mixed}, the first summand is zero if $x\neq2y$, and the second is zero if $y\neq2x$.
Since $\delta_w\neq0$, we have
\begin{equation}\label{eq:section-two}
 x=2y\ \mbox{or}\ y=2x\qquad(x\in X,\ y\in Y,\ x-y\in T).
\end{equation}
If $n$ is composite, by \eqref{eq:section-two} and Lemma \ref{lem:twoslopes}, we have
$$n-|T|\geqslant \min\{n,|X|+|Y|-2d\}\geqslant n+1-|T|,$$
a contradiction.

Thus $n\geqslant5$ is prime and $d=1$. Since $3x\neq0$ for $x\in X$,
for $x,y$ in \eqref{eq:section-two} we have
$$
\begin{array}{lll}
 x=2y\ \Longrightarrow & w+y=w+t\in E', &\delta_{w+y}=-\delta_w,\\
 y=2x\ \Longrightarrow & w+x=w-t\in E', &\delta_{w+x}=-\delta_w.
\end{array}
$$
By Lemma \ref{lem:Kneser},
$$|(X-Y)\cap T|\geqslant \min\{n,|X|+|Y|-1\}+|T|-n\geqslant2.$$
Hence there is a $v\in W\setminus\{w\}$ with $\delta_v=-\delta_w$.

If $E'\subsetneq D$, then by \eqref{eq:section-two}, \eqref{eq:mom-row} holds for $E',D,J$ and every $w\in W$.
By Lemma \ref{lem:moments}, $|W|\leqslant2$. Write $W=\{w,w+e\}$.
Then
$$\{(x,y)\in X\times Y:x-y\in T\}\subseteq\{(2e,e),(e,2e)\}.$$
Put $P=(\mathbb F_n\setminus E')-w$, $Q=(\mathbb F_n\setminus D)-w$,
$s=|Q|+1$ and $t=|P|+1$.
Since $\mathbb F_n\setminus T=P\cup(-Q)\cup\{0\}$, the polynomial
$$F(x,y)=(x+y-3e)(x-y)\prod_{a\in P}(x-y-a)\prod_{b\in Q}(x-y+b)$$
vanishes on $X\times Y$.
We have $\deg F=s+t<n$, $|X|\geqslant s+1$ and $|Y|\geqslant t+1$.
Since $s<t$, by interpolation,
$$
 0=[x^sy^t]F=(-1)^t\left(\binom{s+t-1}{s-1}-\binom{s+t-1}{s}\right)
 =(-1)^t\binom{s+t}s\frac{s-t}{s+t}\neq0,
$$
a contradiction. Thus $E'=E=D$ and (ii) follows.

This completes the proof of Lemma \ref{lem:tri}.
\end{proof}

\begin{lem}\label{lem:graphs}
Let $n$ be odd, $d$ the largest proper divisor of $n$ and $U,V,J\subseteq\mathbb Z_n$ with
$|U|+|V|+|J|\geqslant2n+d+2$. Put
$$\mathcal E=\{(x,y,z)\in U\times V\times J:x+y=z,\ x\neq y\}.$$
Each of the bipartite graphs on $U,V$, on $U,J$ and on $V,J$ defined by the corresponding two coordinates of $\mathcal E$ is connected.
\end{lem}

\begin{proof}
For $x\in U$, $y\in V$ and $z\in J$, we have
$$|V\cap(J-x)|,\ |U\cap(J-y)|,\ |U\cap(z-V)|\geqslant d+2.$$
Thus no vertex is isolated. If one of the graphs is disconnected, denote its two vertex sets by $P,Q$ and the remaining set by $R$.
Write $P=P_1\mathbin{\dot\cup}P_2$, $Q=Q_1\mathbin{\dot\cup}Q_2$,
where $P_i,Q_i\neq\emptyset$ and there are no edges between $P_i$ and $Q_{3-i}$ for $i=1,2$.
For the graph on $U,V$, we have $(P_i\mathbin{\widehat{+}}Q_{3-i})\cap R=\emptyset$.
Otherwise we may take $Q=J$. Then $(P_i\mathbin{\widehat{+}}R)\cap Q_{3-i}=\emptyset$.
By \eqref{eq:odd} for prime $n$ and Proposition \ref{pro:universal} for composite $n$, we have
$$|P_i|+|Q_{3-i}|+|R|\leqslant n+\max\{d,3\},\qquad i=1,2.$$
Hence
$$2n+2d+4\leqslant2n+d+2+|R|\leqslant|P|+|Q|+2|R|\leqslant2n+2\max\{d,3\}.$$
Thus $d=1$, $|R|=3$ and $|P_i|+|Q_{3-i}|=n$ for $i=1,2$.
For the graph on $U,V$, by Theorem \ref{thm:prime}, $P_i=Q_{3-i}$.
Hence $2|P_i|=n$, a contradiction. For the other two graphs,
by Theorem \ref{thm:prime}, $P_1=P_2=R$, a contradiction.

This completes the proof of Lemma \ref{lem:graphs}.
\end{proof}

\begin{lem}\label{lem:progression}
Let $n$ be an odd prime, $Z\subseteq\mathbb F_n$, $|Z|=r\geqslant2$,
$W=\mathbb F_n\setminus Z$ and $J=2^{\wedge}Z$. Suppose that $|J|=2r-3<n$.
For $i\in\mathbb F_n$, let $\emptyset\neq T_i\subsetneq\pi^{-1}(i)$.
Suppose that for some $I\in\{Z,W\}$ we have $|T_i|=1$ for all $i\in I$ and
$\bigcup_{i\in I}T_i$ contains zero and a unit modulo $m$.
If
\begin{equation}\label{eq:strong-step}
 T_{x'}+T_y=T_x+T_{y+d}
\end{equation}
for $x,x'\in Z$, $d=x'-x$, $y,y+d\in W$ and $x'+y\notin J$, then $Z$ is an arithmetic progression.
\end{lem}

\begin{proof}
Suppose that $Z$ is not an arithmetic progression. Since $n>2r-3$, by K\'arolyi \cite{KarolyiInv}, we have $r=3$ or $4$.
For $c\in\mathbb F_n\setminus\{0\}$ and $t\in\mathbb F_n$,
replace $i$ by $ci+t$ and $J$ by $c\cdot J+2t$. Then \eqref{eq:strong-step} still holds.

Let $r=3$. We may take $Z=\{0,1,e\}$ with $3\leqslant e\leqslant(n-1)/2$,
since we may replace $e$ by $1-e$ and $e\notin\{-1,2,1/2\}$.
For distinct $x,x'\in Z$ and $d=x'-x$, we have
$$J\subseteq(x+Z)\cup(x'+Z),\qquad |W\cap(W-d)|\geqslant n-6\geqslant1.$$
Thus \eqref{eq:strong-step} holds for all $y\in W\cap(W-d)$.

Let $r=4$. Since $|J|=5$, there are four distinct elements $z_1,z_2,z_3,z_4$ of $Z$ with $z_1+z_4=z_2+z_3$.
We may take $Z=\{0,1,e,e+1\}$ with $2\leqslant e\leqslant(n-1)/2$.
For $e=2$ or $(n-1)/2$, $Z$ is an arithmetic progression.
Thus $3\leqslant e\leqslant(n-3)/2$ and $n\geqslant11$.
For $y\in W\cap(W-d)$, if $x'+y\in J$, then $x'+y$ is the sum of the two elements of $Z\setminus\{x,x'\}$.
For $d=1,e$, the corresponding values of $y$ are
$$
\begin{array}{c|cc|cc}
 d&\multicolumn{2}{c|}{1}&\multicolumn{2}{c}{e}\\
 (x,x')&(0,1)&(e,e+1)&(0,e)&(1,e+1)\\
 y&2e&-e&2&-1
\end{array}
$$
Since $2e\neq-e$, $2\neq-1$ and $|W\cap(W-d)|\geqslant n-8\geqslant3$,
for each $d=1,e$, \eqref{eq:strong-step} holds for at least one pair for every $y\in W\cap(W-d)$ and for both pairs for some such $y$.

In both cases
$$W=[2,e-1]\cup[e+r-2,n-1],\qquad
y+e,\ y-e+n\in[e+r-2,n-1]\quad(2\leqslant y\leqslant e-1).$$
By \eqref{eq:strong-step}, if $I=Z$, then $T_y$ and $T_{y+d}$ are translates for $d=1,e$ and $y,y+d\in W$.
Hence all $T_y$, $y\in W$, are translates.
If $I=W$, then $T_x$ and $T_{x'}$ are translates for $x'-x=1,e$.
Thus all $T_x$, $x\in Z$, are translates.

Write $T_x=P+v_x$ for $x\in Z$ and $T_y=R+v_y$ for $y\in W$,
where $P,R\subseteq\ker\pi$. Put $H=\operatorname{Stab}(P+R)$.
Since $|P|=1$ or $|R|=1$, we have $H\subsetneq\ker\pi$.
For the indices in \eqref{eq:strong-step}, we have
$$v_{y+d}-v_y\equiv v_{x'}-v_x\pmod H.$$
Put $\alpha=v_1-v_0$ and $\gamma=v_e-v_0$.
For $r=4$ and $d=1,e$, taking $y$ common to both pairs, we have
$v_{e+1}-v_e\equiv\alpha$ and $v_{e+1}-v_1\equiv\gamma\pmod H$, respectively.
Thus
$$v_{y+1}-v_y\equiv\alpha,\qquad v_{y+e}-v_y\equiv\gamma\pmod H$$
whenever the corresponding indices belong to $W$.
For $r=3$, $e+1,2e\in W$. Taking $(x,x')=(1,e)$ in \eqref{eq:strong-step}, we have
$$\gamma-\alpha\equiv v_{2e}-v_{e+1}\equiv(e-1)\alpha\pmod H.$$
For $r=4$, $e+2,2e+2\in W$ and
$$\gamma\equiv v_{2e+2}-v_{e+2}\equiv e\alpha\pmod H.$$
For $2\leqslant y\leqslant e-1$, we have
$$2e\alpha\equiv2\gamma\equiv v_{y+e}-v_{y-e+n}\equiv(2e-n)\alpha\pmod H.$$
Hence $n\alpha\in H$. For any $i,j\in I$, we have $v_i-v_j\in\langle H,\alpha\rangle$.
Since each $T_i$, $i\in I$, is a singleton and $0\in\bigcup_{i\in I}T_i$, we have
$$\bigcup_{i\in I}T_i\subseteq\langle H,\alpha\rangle,\qquad
 |\langle H,\alpha\rangle|\leqslant n|H|<m,$$
a contradiction.

This completes the proof of Lemma \ref{lem:progression}.
\end{proof}

\section{Distinct residues modulo a prime divisor of \texorpdfstring{$m$}{m}}\label{sec:prime}

\begin{pro}\label{pro:strong}
Let $m$ be odd and $n<m$ a prime divisor of $m$. Let $A,B$ be
distinct nonempty subsets of $\mathbb Z_m$, with $0\in B$ and
every element of $B\setminus\{0\}$ a unit. If reduction modulo
$n$ is injective on $B$, then
$$|A\mathbin{\widehat{+}}B|\geqslant\min\{m,|A|+|B|-2\}.$$
\end{pro}
\begin{proof}
Write $\pi:\mathbb Z_m\to\mathbb F_n$ for reduction modulo $n$,
$K=\ker\pi$, $V=\pi(B)$ and $B_x=\{v_x\}$ for $x\in V$.
Let $k=|A|$, $\ell=|B|=|V|$ and $S=A\mathbin{\widehat{+}}B$.
Here $A_x=A\cap\pi^{-1}(x)$ and $S_x=S\cap\pi^{-1}(x)$ for $x\in\mathbb F_n$.
Suppose that $|S|<m$ and $|S|\leqslant k+\ell-3$.
By \eqref{eq:two}, $\ell\geqslant3$.

Let $a=\max_x|A_x|$, $u=\min_x|S_x|$ and put
$$X_i=\{x:|A_x|\geqslant i\},\qquad M_i=\{x:|S_x|\geqslant i\}.$$
Since $nu\leqslant k+\ell-3\leqslant na+n-3$, we have $u\leqslant a$.
Suppose first that $u<a$. For $u<i\leqslant a$, $X_i\mathbin{\widehat{+}}V\subseteq M_i\neq\mathbb F_n$.
Since $M_i=\mathbb F_n$ for $i\leqslant u$ and $X_i=\emptyset$ for $i>a$, by \eqref{eq:odd} for $n$, we have
$$\begin{aligned}
 \ell-3\geqslant |S|-k
 &=\sum_{i=1}^{|K|}(|M_i|-|X_i|)\\
 &\geqslant\sum_{i=u+1}^a(\ell-2-\mathbf{1}_{X_i=V})\\
 &\geqslant(a-u)(\ell-3)\geqslant\ell-3.
\end{aligned}$$
Thus $X_i=V$ and $|M_i|=2\ell-3$ for $u<i\leqslant a$, $|A_y|=u$ for $y\notin V$, and $|S_z|\leqslant a$ for all $z$.
If $a\geqslant u+2$, since $|A_x\setminus\{v_x\}|\geqslant a-1$ for $x\in V$,
we have $V+V\subseteq M_{a-1}\neq\mathbb F_n$.
By Theorem \ref{thm:Chowla},
$$2\ell-1\leqslant|V+V|\leqslant|M_{a-1}|=2\ell-3,$$
a contradiction. Hence $a=u+1$.

Put $J=2^{\wedge}V$. By \eqref{eq:odd} for $n$,
$$2\ell-3\leqslant |J|\leqslant|M_a|=2\ell-3.$$
Thus $J=M_a$ and $|S_z|=u+\mathbf{1}_{z\in J}$.
For distinct $x,x'\in V$, we have
$$A_x+v_{x'}=S_{x+x'}=A_{x'}+v_x.$$
Hence $A_x=v_x+R$ for all $x\in V$, where $R\subseteq K$.
If $u=0$, then $|R|=1$ and $R\neq\{0\}$ since $A\neq B$.
Thus $A\cap B=\emptyset$ and $S=A+B$, contrary to Theorem \ref{thm:Chowla}.

For $x\in V$, $y\notin V$ and $x+y\notin J$, we have
\begin{equation}\label{eq:strong-row}
 S_{x+y}=v_x+A_y.
\end{equation}
Since $0<u<|K|$, by \eqref{eq:strong-row} and Lemma \ref{lem:progression}
with $Z=I=V$, $T_x=B_x$ for $x\in V$ and $T_y=A_y$ for $y\notin V$,
$V$ is an arithmetic progression.
Write $V=\{c+id:0\leqslant i<\ell\}$.
Index $A_{c+id},B_{c+id},S_{2c+id}$ by $i$. Then $V=[0,\ell-1]$ and $J=[1,2\ell-3]$.
For $2\ell-2\leqslant z<n$ and $0\leqslant x<\ell-1$, we have $z-x\in[\ell,n-1]$.
By \eqref{eq:strong-row},
$$S_{z+1}=A_{z-x}+v_{x+1}=S_z+v_{x+1}-v_x.$$
Put $H=\operatorname{Stab}(S_n)$ and $\alpha=v_1-v_0$.
Since $|S_n|=u$, $H\subsetneq K$. Thus
$$S_n=S_{2\ell-2}+(n-2\ell+2)\alpha,\qquad
 v_x\equiv v_0+x\alpha\pmod H\quad(x\in V).$$
For $x=0,\ell-1$, we have
$$2v_x+(R\setminus\{0\})\subseteq S_{2x},\qquad
 u=|S_{2x}|\geqslant|R\setminus\{0\}|\geqslant a-1=u.$$
Hence $S_{2\ell-2}=S_n+2(v_{\ell-1}-v_0)=S_n+(2\ell-2)\alpha$.
Thus $n\alpha\in H$ and
$$B\subseteq v_0+\langle H,\alpha\rangle,\qquad
 |\langle H,\alpha\rangle|\leqslant n|H|<m,$$
which is impossible since $B$ contains zero and a unit.

Let $u=a$. Put $U=X_a$ and $J=\{z:|S_z|=a\}$.
Since
$$na+n-|J|\leqslant|S|\leqslant k+\ell-3\leqslant na-n+|U|+|V|-3,$$
we have $|U|+|V|+|J|\geqslant2n+3$.
If $x\in U$, $y\in V$, $x\neq y$ and $x+y\in J$, then $S_{x+y}=A_x+v_y$.
By Lemma \ref{lem:graphs} applied to the graph on $U,J$, we may write
$$ A_x=\alpha_x+R\quad(x\in U),\qquad S_z=c_z+R\quad(z\in J),$$
where $R\subseteq K$. Put $H=\operatorname{Stab}(R)$.
Since $|R|=a=u<|K|$, $H\subsetneq K$. We have
\begin{equation}\label{eq:strong-section}
 \alpha_x+v_y\equiv c_{x+y}\pmod H
 \quad(x\in U,\ y\in V,\ x\neq y,\ x+y\in J).
\end{equation}
For $n=3$, $U=V=J=\mathbb F_3$. By \eqref{eq:strong-section},
$\alpha_x-v_x\equiv\alpha_y-v_y\pmod H$ for $x,y\in V$.
For $n\geqslant5$, apply Lemma \ref{lem:tri} in $\mathbb Z_m/H$ to \eqref{eq:strong-section}.
Since $0\in B$ and $\langle B\rangle=\mathbb Z_m$, the image of $B$ generates $\mathbb Z_m/H$, of order $m/|H|>n$.
Thus $U=V$ and $\alpha_x-v_x$ is constant modulo $H$.

Replacing $R$ by $R+\alpha_0-v_0$ and $c_z$ by $c_z-\alpha_0+v_0$, we may take $\alpha_x=v_x$ for all $x\in V$.
Put $d_x=2v_x-c_{2x}$ for $x\in V$, $2x\in J$, and
$$L=H\cup\bigcup_{\substack{x\in V\\2x\in J}}(d_x+H).$$
For $n\geqslant5$, by Lemma \ref{lem:tri} (ii), $L/H$ contains two opposite nonzero elements.
For $n=3$, by \eqref{eq:strong-section},
$$d_x\equiv3v_x-\sum_{i=0}^2v_i\pmod H,\qquad
 \sum_{i=0}^2d_i\equiv0\pmod H.$$
Since $\langle3v_1\rangle=K$ and $v_0=0$, $d_1\not\equiv d_0\pmod H$.
If $L/H=\{H,t+H\}$ with $t\notin H$, then
$|\{x:d_x\equiv t\pmod H\}|\in\{1,2\}$. Hence $t\in H$ or $2t\in H$, contrary to $|K/H|$ being odd.
Hence $|L|\geqslant3$ in both cases.

Put $H'=\langle L\rangle$. If $H'\subsetneq K$, then by \eqref{eq:strong-section} and $d_x\in H'$,
$$v_x+v_y\equiv c_{x+y}\pmod {H'}\quad(x,y\in V,\ x+y\in J).$$
By Lemma \ref{lem:unrestricted}, the image of $B$ in $\mathbb Z_m/H'$ is contained in the subgroup of order $n$, contrary to $m/|H'|>n$.
Thus $H'=K$.

Since $2v_x+(R\setminus\{0\})\subseteq S_{2x}=c_{2x}+R$ for $2x\in J$, we have
$$(R\setminus\{0\})+L\subseteq R.$$
If $R\neq\{0\}$, put $D=\operatorname{Stab}((R\setminus\{0\})+L)$.
Since $D\subsetneq K$ and $\langle L\rangle=K$, we have $|L+D|\geqslant2|D|$.
By Lemma \ref{lem:Kneser},
$$1\geqslant |R|-|R\setminus\{0\}|\geqslant|L+D|-|D|\geqslant|D|.$$
Thus $|D|=1$ and $|L|\leqslant2$, a contradiction.
Hence $R=\{0\}$, $a=1$ and $A=B$, a contradiction.

This completes the proof of Proposition \ref{pro:strong}.
\end{proof}

\section{Restricted sums in cosets of a subgroup}\label{sec:fibres}
Throughout this section let $m=nh$ be odd, $n,h>1$, $G=\mathbb Z_m$, $Q=\mathbb Z_n$ and let $\pi:G\longrightarrow Q$ be reduction modulo $n$. Put $H=\ker\pi$. Let $A,B\subseteq G$ be nonempty with $A\neq B$, $0\in B$ and $\gcd(y,m)=1$ for all $y\in B\setminus\{0\}$. Write
$$S=A\mathbin{\widehat{+}}B,\qquad k=|A|,\quad \ell=|B|,\quad X=\pi(A),\quad Y=\pi(B).$$
For $i\in Q$, let
$$A_i=A\cap\pi^{-1}(i),\quad B_i=B\cap\pi^{-1}(i),\quad S_i=S\cap\pi^{-1}(i)$$
and $a_i=|A_i|$, $b_i=|B_i|$, $s_i=|S_i|$. Put
$$a=\max_{i\in Q}a_i,\qquad b=\max_{i\in Q}b_i,\qquad u=\min_{i\in Q}s_i$$
and, for $1\leqslant t\leqslant h$, put
$$X_t=\{i:a_i\geqslant t\},\quad Y_t=\{i:b_i\geqslant t\},\quad M_t=\{i:s_i\geqslant t\}.$$
Then $X=X_1$, $Y=Y_1$, $B_0=\{0\}$ and $Y$ satisfies Chowla's condition in $Q$.

Throughout this section we suppose that $b\geqslant2$, that \eqref{eq:odd} holds for $n$ and $h$ and that
\begin{equation}\label{eq:local}
\langle y-y'\rangle=H\quad\text{for all }y,y'\in B_j,\ y\neq y',\ j\in Y.
\end{equation}
Let $i\in X$, $j\in Y$, $x\in A_i$ and $y\in B_j$. By \eqref{eq:local}, $B_j-y$ satisfies Chowla's condition in $H$. If $i\neq j$, then $A_i\cap B_j=\emptyset$. By Theorem \ref{thm:Chowla} applied to $A_i-x$ and $B_j-y$ in $H$, we have
\begin{equation}\label{eq:off}
s_{i+j}\geqslant|A_i+B_j|\geqslant\min\{h,a_i+b_j-1\}\qquad(i\neq j).
\end{equation}
If $i=j$, by \eqref{eq:odd} applied to $A_i-y$ and $B_i-y$ in $H$, we have
\begin{equation}\label{eq:on}
s_{2i}\geqslant|A_i\mathbin{\widehat{+}}B_i|
\geqslant\min\{h,a_i+b_i-2-\mathbf{1}_{A_i=B_i}\}.
\end{equation}
Since $(A_i\setminus\{y\})+y,\ x+(B_j\setminus\{x\})\subseteq S_{i+j}$, we have
\begin{equation}\label{eq:fix}
s_{i+j}\geqslant\max\{a_i,b_j\}-\mathbf{1}_{i=j}.
\end{equation}

For $x\in X_a$, put $E_x=\{j\in Y\setminus\{x\}:s_{2j}<a_j\}$.
By \eqref{eq:on} and \eqref{eq:fix}, for $j\in E_x$ we have $s_{2j}=a_j-1$ and either
$$b_j=1,\quad B_j\subseteq A_j,\qquad\text{or}\qquad a_j=b_j=2,\quad A_j=B_j.$$
Let $1\leqslant t\leqslant a$. By \eqref{eq:off},
$$(X_t+Y)\setminus\big((x+Y)\cup M_t\big)\subseteq\{2j:j\in E_x,\ a_j=t\}.$$
If $|X_t|+|Y|\leqslant n+1$, then by Theorem \ref{thm:Chowla},
\begin{equation}\label{eq:outside}
 |M_t\setminus(x+Y)|\geqslant |X_t|-1-|\{j\in E_x:a_j=t\}|.
\end{equation}

\begin{lem}\label{lem:asym-small}
If $|X|+|Y|\leqslant n+1$, then
$$|S|\geqslant k+\ell-2.$$
\end{lem}

\begin{proof}
Suppose, for a contradiction, that $|S|\leqslant k+\ell-3$.
Since $X\mathbin{\widehat{+}}Y\subseteq M_1$, by \eqref{eq:odd} in $Q$ we have
\begin{equation}\label{eq:small-first}
 |M_1|\geqslant |X|+|Y|-2-\mathbf{1}_{X=Y}.
\end{equation}

Suppose first that $a\geqslant2$. Let $x\in X_a$. By \eqref{eq:outside},
$$\sum_{i\notin x+Y}s_i\geqslant\sum_{t=1}^a|M_t\setminus(x+Y)|
\geqslant k-a-|E_x|.$$
By \eqref{eq:off} and \eqref{eq:fix},
$$s_x\geqslant b_0+a-2+\mathbf{1}_{x\neq0},\qquad
s_{x+j}\geqslant b_j+\mathbf{1}_{b_j<h}\quad(j\in Y\setminus\{0,x\}).$$
Since $b_j<h$ for $j\in E_x$, we have
$$\begin{aligned}
s_x-b_0+\sum_{j\in Y\setminus\{0,x\}}(s_{x+j}-b_j)
&\geqslant a-2+\mathbf{1}_{x\neq0}+|Y\setminus(\{0,x\}\cup Y_h)|\\
&\geqslant a-2+|E_x|.
\end{aligned}$$
Thus $x\in Y\setminus\{0\}$ and $s_{2x}<b_x$. By \eqref{eq:on}, $a=b_x=2$ and $A_x=B_x$.
Since $s_{2x}=1$, we have $1+|Y\setminus(\{0,x\}\cup Y_h)|=|E_x|$. Hence
$$0\in E_x,\qquad Y\setminus(\{x\}\cup Y_h)=E_x.$$
Put $D=X_2$ and $F=Y_h$. Since $x$ is arbitrary,
$$D=\{j:b_j=2\},\qquad A_j=B_j\quad(j\in Y\setminus F).$$
Thus
$$k=|X|+|D|,\qquad \ell=|Y|+|D|+(h-1)|F|.$$

If $F\neq\emptyset$, then $F\cap(\{0\}\cup D)=\emptyset$ and
$F+(\{0\}\cup D)\subseteq M_h$. By Theorem \ref{thm:Chowla},
$$|M_h|\geqslant |F|+|D|.$$
If $X=Y$, then by \eqref{eq:fix}, $Y+F\subseteq M_2$. Hence $|M_2|\geqslant |Y|\geqslant |F|+|D|+1$.
By \eqref{eq:small-first}, in either case we have
$$\begin{aligned}
|S|&\geqslant |M_1|+|M_2|+(h-2)|M_h|\\
&\geqslant |X|+|Y|-2+(h-1)(|F|+|D|)\geqslant k+\ell-2,
\end{aligned}$$
a contradiction.

Hence $F=\emptyset$ and $Y\subsetneq X$ since $A\neq B$. By \eqref{eq:off},
$$x+(X\setminus\{x\})\subseteq M_2,\qquad x+(D\setminus\{x\})\subseteq M_3.$$
Thus $|M_2|\geqslant |X|-1\geqslant |Y|\geqslant |D|+1$ and $|M_3|\geqslant|D|-1$.
By \eqref{eq:small-first}, $|S|\geqslant |X|+|Y|-2+2|D|=k+\ell-2$, a contradiction.

Let $a=1$. Then $k=|X|$. By \eqref{eq:fix}, for any $x\in X$,
$$\sum_{t=2}^h|M_t|
\geqslant\sum_{j\in Y_2}(b_j-1)-\mathbf{1}_{x\in Y_2}
=\ell-|Y|-\mathbf{1}_{x\in Y_2}.$$
If $X\subseteq Y_2$, then $2\cdot X\subseteq M_1$. By Theorem \ref{thm:Chowla},
$$|M_1|=|X+Y|\geqslant k+|Y|-1,$$
a contradiction. Taking $x\in X\setminus Y_2$, by \eqref{eq:small-first} we obtain
$$X=Y,\qquad |M_1|=2|Y|-3,\qquad \sum_{t=2}^h|M_t|=\ell-|Y|.$$
Since $0\in X$ and $0\notin Y_2$, by \eqref{eq:off} we have $Y_t\subseteq M_t$ for $2\leqslant t\leqslant h$.
As $\sum_{t=2}^h|Y_t|=\ell-|Y|$, we have $M_2=Y_2$.

Since $b\geqslant2$, take $p\in Y_2$. By \eqref{eq:off},
$$p+(Y\setminus\{p\})\subseteq M_2=Y_2\subseteq Y\setminus\{0\}.$$
Hence $Y_2=Y\setminus\{0\}$. By \eqref{eq:fix}, $2\cdot Y_2\subseteq M_1$.
Thus $(Y+Y)\setminus\{0\}\subseteq M_1$. By Theorem \ref{thm:Chowla},
$$2|Y|-3=|M_1|\geqslant|Y+Y|-1\geqslant2|Y|-2,$$
a contradiction.

This completes the proof of Lemma \ref{lem:asym-small}.
\end{proof}

In the remaining lemmas of this section we suppose that $|X|+|Y|\geqslant n+2$ and $|S|<m$.
For any $z\in Q$, $|X\cap(z-Y)|\geqslant2$. Since $n$ is odd,
$$Q=X\mathbin{\widehat{+}}Y\subseteq M_1.$$
Thus $1\leqslant u<h$.

\begin{lem}\label{lem:largeA}
If $a\geqslant u+2$, then
$$|S|\geqslant k+\ell-2.$$
\end{lem}

\begin{proof}
Suppose, for a contradiction, that $|S|\leqslant k+\ell-3$. Take $x\in X_a$ and $z\in Q$ such that $s_z=u$. Put $v=z/2$.
By \eqref{eq:fix}, $x\notin z-Y$ and
$$X_t\cap(z-Y)\subseteq\{v\},\qquad |X_t|+|Y|\leqslant n+1\quad(u<t\leqslant a).$$
For $j\in Y$, put
$$e_j=\mathbf{1}_{j\in E_x\cap X_{u+1}},\qquad c_j=\min\{u,a_{z-j}\},\qquad g_j=s_{x+j}-b_j.$$
By \eqref{eq:outside},
$$\sum_{w\notin x+Y}s_w\geqslant u(n-|Y|)+\sum_{t=u+1}^a(|X_t|-1)-\sum_{j\in Y}e_j.$$
Since
$$k=\sum_{w\notin z-Y}\min\{u,a_w\}+\sum_{j\in Y}c_j+\sum_{t=u+1}^a|X_t|,$$
we have
\begin{equation}\label{eq:budget}
 -3\geqslant |S|-k-\ell\geqslant u-a+\sum_{j\in Y}(g_j-c_j-e_j).
\end{equation}

Since $B_0=\{0\}$, we have $g_0\geqslant a-1-\mathbf{1}_{x=0}$ and $e_0\leqslant\mathbf{1}_{x\neq0}$.
Let $j\in Y\setminus\{0,v\}$. By \eqref{eq:off}, $c_j\leqslant\max\{0,u+1-b_j\}$.
If $j\neq x$, then, since $e_j=0$ for $b_j\geqslant3$,
$$g_j\geqslant\min\{a-1,h-b_j\}\geqslant c_j+e_j.$$
If $j=x$, then $e_j=0$. For $b_j=1$ we have $g_j\geqslant a-2\geqslant u$.
For $b_j\geqslant2$, by \eqref{eq:on},
$$g_j\geqslant\min\{a-3,h-b_j\}\geqslant c_j.$$

Since $c_0\leqslant u$, by \eqref{eq:budget} we have $v\in Y\setminus\{0\}$ and $g_v<c_v+e_v$.
Since $x\notin z-Y$, $x\neq v$. By \eqref{eq:off},
$$\min\{a-1,h-b_v\}\leqslant g_v<c_v+e_v\leqslant u+1\leqslant a-1.$$
As $e_v=1$ implies $a_v>u$, we have $c_v+e_v\leqslant a_v$. Hence $a_v+b_v\geqslant h+1$.
By \eqref{eq:on},
$$h+1\leqslant a_v+b_v\leqslant u+2+\mathbf{1}_{A_v=B_v}\leqslant h+1.$$
Thus
$$a=h,\qquad u=h-2,\qquad A_v=B_v,\qquad a_v=b_v=(h+1)/2.$$
Also $g_v-c_v-e_v\geqslant h-b_v-a_v=-1$. Hence equality holds in \eqref{eq:budget}, and
$$\begin{gathered}
 c_0=u,\qquad g_0-e_0=h-2,\qquad g_j=c_j+e_j\quad(j\in Y\setminus\{0,v\}),\\
 a_i\geqslant h-2\quad(i\notin z-Y).
\end{gathered}$$
If $x=0$, then $s_0=g_0+1=h-1$. If $x\neq0$, then $g_0=h-1$, $e_0=1$ and $s_0<a_0\leqslant h$.
In either case $s_0<h$.

Put $F=Y_h$ and $D=Y_2\setminus F$. We have $v\in D$.
For $j\in D\setminus\{v\}$, by \eqref{eq:off} and \eqref{eq:on}, $s_{x+j}=h$, since $a_x=h>b_j\geqslant2$.
Thus
$$h-b_j=g_j=c_j+e_j\leqslant h-1-b_j+e_j.$$
Hence $e_j=1$, $A_j=B_j$, $a_j=b_j=2$ and $s_{2j}=1$.
Since $u=h-2$, for $h\geqslant5$ we have $D=\{v\}$.

Let $h=3$. We have $s_{2j}=1$ for all $j\in D$.
Since $z$ is arbitrary, $i/2\in D$ for each $i$ with $s_i=1$. Thus
$$\{i:s_i=1\}=2\cdot D,\qquad |S|=2n-|D|+|M_3|.$$
For $j\neq v$ with $a_{z-j}b_j>0$, by \eqref{eq:off}, $a_{z-j}+b_j\leqslant2$. Thus
\begin{equation}\label{eq:three-count}
 k+\ell=\sum_{j\in Q}(a_{z-j}+b_j)\leqslant 2n+2+|X_3|+|F|.
\end{equation}
Since $v\in Y\setminus X_3$ and $X_3\mathbin{\widehat{+}}Y\subseteq M_3\neq Q$, by \eqref{eq:odd},
$$\begin{aligned}
2n-1+|X_3|+|F|
&\geqslant k+\ell-3\geqslant |S|\\
&\geqslant 2n-|D|+|X_3|+|Y|-2\\
&\geqslant 2n-1+|X_3|+|F|.
\end{aligned}$$
Hence $Y=\{0\}\mathbin{\dot\cup}D\mathbin{\dot\cup}F$. By equality in \eqref{eq:three-count},
$$a_z=1,\quad a_{z-j}=0\quad(j\in Y_2\setminus\{v\}),\qquad
a_{z-j}\geqslant2\quad(j\notin Y).$$
Since $a_v=2$, we have $\{i:a_i=1\}=\{z\}$ for every $z\in 2\cdot D$.

Hence $D=\{v\}$ for all $h\geqslant3$.
For $j\in Y\setminus(\{0,v\}\cup F)$, we have $b_j=1$ and
$$c_j=g_j-e_j\geqslant h-1-\mathbf{1}_{j=x}-e_j\geqslant h-2.$$
For $j\in F$, by \eqref{eq:off}, $a_{z-j}=0$. Since $c_0=h-2$, we have
$$X=Q\setminus(z-F),\qquad a_i\geqslant h-2\quad(i\in X\setminus\{v\}).$$
Since $s_0<h$ and $0\notin F$, by \eqref{eq:off}, $-F\subseteq Q\setminus X=z-F$.
Hence $F=F+z$. Since $z=2v$ generates $Q$, we have $F=\emptyset$ and $X=Q$.
By \eqref{eq:off} applied to $A_{-v},B_v$,
$$h-2\leqslant a_{-v}\leqslant h-b_v=(h-1)/2.$$
Thus $h=3$, $a_{-v}=1$ and $-v=z=2v$. Since $v$ generates $Q$, $n=3$.

Since $a=3$, $a_v=2$ and $a_{-v}=1$, we have $a_0=3$.
Write $A_v=B_v=\{p,q\}$ and $A_{-v}=\{r\}$.
Since $\{r,p+q\}\subseteq S_{2v}$, we have $r=p+q$. If $-r\notin B_v$, then
$$0=p+q-r=\sum_{y\in p+H}y=3p,$$
contrary to $\gcd(p,9)=1$. Hence $-r\in B_v$ and
$$H=(A_0\setminus\{0\})\cup\{r+(-r)\}\subseteq S_0,$$
contrary to $s_0<h$.

This completes the proof of Lemma \ref{lem:largeA}.
\end{proof}

In the remaining lemmas of this section we further assume that $a\leqslant u+1$.

\begin{lem}\label{lem:rectangle}
If $u=a+b-1$, then $|S|\geqslant k+\ell-2$.
\end{lem}

\begin{proof}
Suppose, for a contradiction, that $|S|\leqslant k+\ell-3$.
Let $q$ be the least prime divisor of $n$, $d=n/q$, $U=X_a$, $V=Y_b$ and $J=\{z:s_z=u\}$.
Since $Y\cap q\mathbb Z_n=\{0\}$ and $b_0=1<b$,
$$k\leqslant(a-1)n+|U|,\qquad \ell\leqslant (b-1)(n-d)+|V|+1.$$
Thus
\begin{equation}\label{eq:rectcount}
\begin{aligned}
 (a+b)n-|J|\leqslant|S|\leqslant k+\ell-3
 \leqslant (a+b-2)n+|U|+|V|-(b-1)d-2.
\end{aligned}
\end{equation}
Hence $|U|+|V|+|J|\geqslant2n+(b-1)d+2$. Since $|V|<n$, we have $n\geqslant5$.

Let $\mathcal E$ be as in Lemma \ref{lem:graphs}. For $(x,y,z)\in\mathcal E$, by \eqref{eq:off},
\begin{equation}\label{eq:rect-sum}
 A_x+B_y=S_z,\qquad |A_x+B_y|=a+b-1<h.
\end{equation}
If $a=1$, then $S_z$ is a translate of $B_y$.
By Lemma \ref{lem:graphs} applied to $V,J$, the sets $B_y$, $y\in V$, are translates.

Let $a\geqslant2$. If $u=h-1$, write $\pi^{-1}(z)\setminus S_z=\{t_z\}$.
Since $a+b=h$, by \eqref{eq:rect-sum},
$$\pi^{-1}(x)\setminus A_x=t_z-B_y,\qquad \pi^{-1}(y)\setminus B_y=t_z-A_x.$$
If $u\leqslant h-2$, take $x'\in A_x$, $y'\in B_y$ and put $C=A_x-x'$, $D=B_y-y'$.
By \eqref{eq:local}, $\langle D\rangle=H$ and $\operatorname{ord}(t)=h$ for $t\in D\setminus\{0\}$.
If $0\neq t\in\operatorname{Stab}(D\setminus\{0\})$, then $t\in D-D$ and $\langle t\rangle=H$.
This gives $D\setminus\{0\}=H$, a contradiction.
By \eqref{eq:rect-sum},
$$|C|\geqslant2,\qquad |H\setminus(C+D)|\geqslant2,\qquad
 |C+D|-|C|=|D|-1.$$
Thus $D$ is $2$-separable and $\kappa_2(D)\leqslant|D|-1$.
By Hamidoune, Serra and Z\'emor \cite[Theorem 14 in the arXiv version]{HSZ},
$D$ is an arithmetic progression with difference $e$, where $\langle e\rangle=H$.
Put $C_i=C+\{je:0\leqslant j\leqslant i\}$ for $0\leqslant i<b$.
Since $C_i=C_{i-1}\cup(C_{i-1}+e)$ and $C_i\neq H$,
$$b-1=|C_{b-1}|-|C|=\sum_{i=1}^{b-1}(|C_i|-|C_{i-1}|)\geqslant b-1.$$
Hence $|C_1|=|C|+1$. By \eqref{eq:one-step}, $C$ is an arithmetic progression with difference $e$.
Since $2\leqslant a,b\leqslant h-2$, by \eqref{eq:interval}, this difference is unique up to sign for each of $C,D$.

Thus if $(x,y,z),(x',y,z')\in\mathcal E$, then $A_x,A_{x'}$ are translates.
If $(x,y,z),(x,y',z')\in\mathcal E$, then $B_y,B_{y'}$ are translates.
By Lemma \ref{lem:graphs} applied to $U,V$, we may write, for all $a\geqslant1$,
$$ A_x=\alpha_x+P\quad(x\in U),\qquad B_y=\beta_y+R\quad(y\in V),$$
where $P,R\subseteq H$. Put $T=P+R$.
By \eqref{eq:rect-sum}, $|T|=u$ and $S_z=\sigma_z+T$ for $z\in J$.
If $a=1$, by \eqref{eq:local} and $b<h$, $\operatorname{Stab}(T)=\operatorname{Stab}(R)=\{0\}$.
If $a\geqslant2$, then $|H\setminus T|=1$ or $T$ is a proper arithmetic progression with generating difference.
In either case $\operatorname{Stab}(T)=\{0\}$ by \eqref{eq:interval}.
By \eqref{eq:rect-sum},
\begin{equation}\label{eq:rect-section}
 \alpha_x+\beta_y=\sigma_z\quad ((x,y,z)\in\mathcal E).
\end{equation}

Suppose that Lemma \ref{lem:tri} (i) does not hold for $\alpha,\beta,\sigma$.
By \eqref{eq:rectcount}, \eqref{eq:rect-section} and Lemma \ref{lem:tri} (ii),
$n$ is prime, $U=V$, $2|U|+|J|=2n+3$ and $b=2$.
Write $\beta_x-\alpha_x=c$ for $x\in U$.
Replacing $R,T,\beta_x,\sigma_z$ by $R+c,T+c,\beta_x-c,\sigma_z-c$, respectively,
we have $\alpha_x=\beta_x$ on $U$. For some $x,x'\in U$ with $2x,2x'\in J$,
$$2\alpha_x-\sigma_{2x}=-(2\alpha_{x'}-\sigma_{2x'})=t\neq0.$$
Since $2\alpha_i+(P\mathbin{\widehat{+}}R)\subseteq S_{2i}$ for $i=x,x'$, we have
$$P\mathbin{\widehat{+}}R\subseteq T\cap(T+t)\cap(T-t).$$
Write $R=\{r,r+e\}$. By \eqref{eq:local}, $\langle e\rangle=H$.
Since $|P+R|=|P|+1<h$, by \eqref{eq:one-step}, $T$ is an arithmetic progression with difference $e$.
If $u=h-1$, then $|T\cap(T+t)\cap(T-t)|=h-3$ since $2t\neq0$.
For $u\leqslant h-2$, by \eqref{eq:interval}, $|T\cap(T+t)|\leqslant u-2$ unless $t=\pm e$.
For $t=\pm e$, $|T\cap(T+t)\cap(T-t)|=u-2$.
By \eqref{eq:odd} in $H$,
$$u-1-\mathbf{1}_{P=R}\leqslant|P\mathbin{\widehat{+}}R|\leqslant u-2.$$
Thus $P=R$, $a=b=2$ and $A_x=B_x$ for $x\in U$.
By equality in \eqref{eq:rectcount}, $a_y=b_y=1$ for $y\notin U$.

Since $A\neq B$, take $w\notin U$ with $A_w\neq B_w$ and put $D=A_w\cup B_w$.
Since $|U|+|J|>n$, we have $U\cap(J-w)\neq\emptyset$.
For $x\in U\cap(J-w)$, $D+A_x\subseteq S_{w+x}$. By Theorem \ref{thm:Chowla} in $H$,
$$3=|D|+|A_x|-1\leqslant|D+A_x|\leqslant s_{w+x}=3.$$
By \eqref{eq:one-step}, $D=\alpha_w+P$ for some $\alpha_w\in\pi^{-1}(w)$.
Put $\beta_w=\alpha_w$. Since $\operatorname{Stab}(T)=\{0\}$, we have
$$\alpha_w+\beta_x=\alpha_x+\beta_w=\sigma_{w+x}\qquad(x\in U\cap(J-w)).$$
Thus \eqref{eq:rect-section} holds with $U\cup\{w\}$ in place of both $U$ and $V$.
Since $2|U\cup\{w\}|+|J|=2n+5$, Lemma \ref{lem:tri} (i) holds, a contradiction.

Let $L$ be the subgroup of order $n$ of $\mathbb Z_m$. By Lemma \ref{lem:tri} (i),
$|\pi(L)|\geqslant|U|>d$. Thus $\pi(L)=Q$ and $\gcd(n,h)=1$.
In $\mathbb Z_n\times\mathbb Z_h$, $L=\mathbb Z_n\times\{0\}$ and
$$A_x=\{x\}\times P'\quad(x\in U),\qquad
 B_y=\{y\}\times R'\quad(y\in V),\qquad |P'+R'|=u.$$
Since $0\notin V$, $R'\subseteq\mathbb Z_h^\times$. By Theorem \ref{thm:Chowla},
$$|P'\cup(P'+R')|=|P'+(R'\cup\{0\})|\geqslant\min\{h,a+b\}=u+1.$$
Since $|U|+|V|\geqslant n+2$, $U\mathbin{\widehat{+}}V=Q$.
Noting that $0\in B$, we have
$$\big(Q\times(P'+R')\big)\mathbin{\dot\cup}
 \big((U\setminus\{0\})\times(P'\setminus(P'+R'))\big)\subseteq S.$$
Hence
$$|S|\geqslant un+|U|-1=(a-1)n+|U|+bn-1\geqslant k+\ell-1,$$
a contradiction.

This completes the proof of Lemma \ref{lem:rectangle}.
\end{proof}

\begin{lem}\label{lem:largeB}
Let $n$ be prime. If $b\geqslant u+2$, then
$$|S|\geqslant k+\ell-2.$$
\end{lem}

\begin{proof}
Suppose, for a contradiction, that $|S|\leqslant k+\ell-3$.
Take $z\in Q$ such that $s_z=u$ and put $v=z/2$. We have $u\leqslant h-2$ and $|X|\geqslant2$.

Suppose first that $|X|\geqslant3$. Since $n$ is prime, each nonempty $Y_j$ satisfies Chowla's condition in $Q$. By \eqref{eq:fix},
$$Y_{u+1}\cap(z-X)\subseteq\{v\},\qquad Y_{u+2}\cap(z-X)=\emptyset.$$
Put $t=|Y_{u+1}\cap(z-X)|$ and $\delta=\max\{0,a_v+b_v-u-1\}$ if $v\in X$, and put $\delta=0$ otherwise.
By \eqref{eq:off} and \eqref{eq:on}, $\delta\leqslant2$ and
$$\begin{aligned}
\sum_{i\in X}(a_i+b_{z-i})&\leqslant (u+1)|X|+\delta,\\
\sum_{i\notin z-X}b_i&\leqslant u(n-|X|)+\sum_{j=u+1}^b|Y_j|-t.
\end{aligned}$$
Thus
\begin{equation}\label{ceh:large-count}
 nu+\sum_{j=u+1}^b |M_j|\leqslant |S|\leqslant k+\ell-3
 \leqslant nu+|X|-3+\sum_{j=u+1}^b|Y_j|+\delta-t.
\end{equation}
By \eqref{eq:fix}, $X\mathbin{\widehat{+}}Y_j\subseteq M_j$ for $u+1\leqslant j\leqslant b$ and
$X+Y_{u+2}\subseteq M_{u+1}$. Since $z\notin M_{u+1}$, by \eqref{eq:odd} and Theorem \ref{thm:Chowla},
\begin{equation}\label{ceh:large-level}
\begin{aligned}
 |M_j|-|Y_j|&\geqslant |X|-2-\mathbf{1}_{X=Y_j}\quad(u+1\leqslant j\leqslant b),\\
 |M_{u+1}|&\geqslant |X|+|Y_{u+2}|-1.
\end{aligned}
\end{equation}
If $\delta=0$, by \eqref{ceh:large-count} and \eqref{ceh:large-level},
$$|X|-3\geqslant\sum_{j=u+1}^b(|M_j|-|Y_j|)\geqslant2(|X|-3).$$
Thus $|X|=3$, $Y_{u+1}=Y_{u+2}=X$ and $|M_{u+1}|=3$, contrary to \eqref{ceh:large-level}.

Hence $\delta>0$ and $v\in X\cap Y$. Since $v\notin Y_{u+2}$ and $\mathbf{1}_{X=Y_{u+1}}\leqslant t$, by \eqref{ceh:large-count} and \eqref{ceh:large-level},
$$\begin{aligned}
|X|-1-t&\geqslant |X|-3+\delta-t
\geqslant\sum_{j=u+1}^b(|M_j|-|Y_j|)\\
&\geqslant (b-u)(|X|-2)-\mathbf{1}_{X=Y_{u+1}}
\geqslant2(|X|-2)-t.
\end{aligned}$$
Thus $|X|=3$, $b=u+2$, $\delta=2$, $t=\mathbf{1}_{X=Y_{u+1}}$ and equality holds in \eqref{ceh:large-count}.
By \eqref{eq:on}, $A_v=B_v$ and $a_v=b_v=(u+3)/2\geqslant2$. Moreover,
$$|M_{u+1}|=|Y_{u+1}|+1-t,\qquad |M_{u+2}|=|Y_{u+2}|+1.$$
By \eqref{eq:off}, $v+(Y_{u+1}\setminus\{v\})\subseteq M_{u+2}$. By \eqref{ceh:large-level},
$$|Y_{u+1}|-t\leqslant |M_{u+2}|=|Y_{u+2}|+1\leqslant |M_{u+1}|-1=|Y_{u+1}|-t.$$
Thus $M_{u+2}=v+(Y_{u+1}\setminus\{v\})$.
If $t=1$, take $w\in Y_{u+2}$ and write $X=Y_{u+1}=\{v,w,e\}$.
Then $w+e\in M_{u+2}=\{v+w,v+e\}$, a contradiction.

Hence $t=0$, $v\notin Y_{u+1}$ and $(u+3)/2\leqslant u$. Since $z\notin X+Y_{u+1}$, by Theorem \ref{thm:Chowla},
$$|X+Y_{u+1}|\geqslant |Y_{u+1}|+2>|M_{u+1}|.$$
By \eqref{eq:fix}, there exists $w\in X\cap(Y_{u+1}\setminus Y_{u+2})$ such that $2w\notin M_{u+1}$.
By \eqref{eq:on}, $a_w\leqslant1+\mathbf{1}_{A_w=B_w}$.
Since $b_w=u+1\geqslant4$, we have $a_w=1$. By equality in \eqref{ceh:large-count}, $b_{z-w}=u$.
Since $z-w\neq v$ and $a_v\geqslant3$, by \eqref{eq:off} we have
$$v+z-w\in M_{u+2}=v+Y_{u+1},$$
contrary to $b_{z-w}=u$.

Let $|X|=2$. Then $Y=Q$. Write $X=\{i,j\}$ with $a_i=a\geqslant a_j$ and put $t=j-i$.
If $a=1$, then by \eqref{eq:fix},
$$|S|\geqslant\sum_{y\in Q}\max\{b_y,b_{y-t}\}-2
=\ell-2+\sum_{y\in Q}\max\{0,b_y-b_{y-t}\}.$$
Since $t$ generates $Q$, take $1\leqslant r<n$ such that $b_{rt}=b$. Then
$$|S|\geqslant\ell-2+\sum_{p=1}^r(b_{pt}-b_{(p-1)t})=\ell+b-3\geqslant\ell,$$
a contradiction.

Let $a\geqslant2$. If $a=a_j$, choose $i$ such that $2i\neq z$.
Put $c=z-i$, $d=z-j=c-t$ and $g_y=\min\{a-1,h-b_y\}$ for $y\in Q$.
By \eqref{eq:off} and \eqref{eq:on},
$$a+b_c,\ a_j+b_d\leqslant u+3\leqslant h+1.$$
Hence $g_c=a-1$ and $g_d\geqslant a_j-1$. By \eqref{eq:off},
\begin{equation}\label{eq:two-rows}
 k-3\geqslant |S|-\ell
 =\sum_{y\in Q}(s_{i+y}-b_y)
 \geqslant s_{2i}-b_i+\sum_{y\neq i}g_y.
\end{equation}
If $s_{2i}<b_i$, then by \eqref{eq:on}, $a=b_i=2$ and $s_{2i}=1$.
Since $2i-j\neq j$, by \eqref{eq:fix} we have $a_j=1$.
Thus in all cases
$$s_{2i}-b_i\geqslant a_j-a.$$

If $i\notin\{c,d\}$, by \eqref{eq:two-rows} we have $s_{2i}<b_i$, and hence $a=2$ and $a_j=1$.
By \eqref{eq:fix}, $b_d\leqslant u+1<h$. Thus $g_c=g_d=1$ and $|S|-\ell\geqslant-1+2=k-2$, a contradiction.

Put $e=d-t$. Then $e\notin\{c,d\}$ since $n$ is odd. If $i=d$, then $j=c$ and $j+e=2i$.
By \eqref{eq:fix}, $s_{2i}\geqslant b_e$. Thus
$$\begin{aligned}
s_{2i}-b_i+g_e
&=\min\{s_{2i}-b_i+a-1,\ s_{2i}-b_i+h-b_e\}\\
&\geqslant \min\{a_j-1,h-b_d\}=a_j-1.
\end{aligned}$$
Together with $g_c=a-1$, this contradicts \eqref{eq:two-rows}.

Hence $i=c$ and $a>a_j$. Since $j\neq d$, by \eqref{eq:off}, $b_d\leqslant u+1-a_j\leqslant h-1-a_j$.
Thus $g_d\geqslant a_j$. By \eqref{eq:on} and \eqref{eq:two-rows},
$$k-3\geqslant |S|-\ell\geqslant a-2-\mathbf{1}_{A_i=B_i}+a_j+\sum_{y\notin\{c,d\}}g_y\geqslant k-3.$$
Hence
$$A_i=B_i,\qquad s_{i+d}=b_d+a_j,\qquad b_y=h\quad (y\notin\{c,d\}).$$
Since $b_0=1$ and $b_c=a\geqslant2$, we have $d=0$. Thus $j=z=2i$.
Since $b_e=h$, by \eqref{eq:fix},
$$h-1\geqslant1+a_j=s_{i+d}=s_{j+e}\geqslant h-\mathbf{1}_{j=e}.$$
Hence $a_j=h-2$ and $j=e=-i$. Thus $n=3$. Since $a_j<b_j=h$, by \eqref{eq:on},
$$h-1=s_{2j}\geqslant\min\{h,a_j+h-2\}.$$
Hence $a_j=1$, $h=3$, $u=1$ and $a=2$.

Write $A_i=B_i=\{p,q\}$ and $A_j=\{r\}$. Since $\{r,p+q\}\subseteq S_z$, we have $r=p+q$.
If $2r\notin B_i$, then
$$3r=p+q+2r=\sum_{y\in p+H}y=3p,$$
contrary to $\pi(r)=j\neq i=\pi(p)$. Hence $2r\in B_i$ and
$$\pi^{-1}(i)=B_i\cup\big(r+(B_j\setminus\{r\})\big)\subseteq S_i,$$
contrary to $s_i=2$.

This completes the proof of Lemma \ref{lem:largeB}.
\end{proof}

For the following two lemmas, put
$$\tau_i=n-|X_i|-|Y_{u+2-i}|\quad(1\leqslant i\leqslant u+1),\qquad
\tau=\sum_{i=1}^{u+1}\tau_i.$$
Since $a\leqslant u+1$,
$$k+\ell=(u+1)n-\tau+\sum_{j=u+2}^h|Y_j|,\qquad
 |S|=un+\sum_{j=u+1}^h|M_j|.$$
For $y\in G\setminus S$,
$$k+\ell-m\leqslant |A\cap(y-B)|\leqslant1.$$
If $k+\ell=m+1$, then $|S|\geqslant m-1=k+\ell-2$ by Lemma \ref{lem:boundary}.
Thus if $|S|\leqslant k+\ell-3$, then $k+\ell\leqslant nh$ and
\begin{equation}\label{eq:primetau}
 |M_{u+1}|+\sum_{j=u+2}^h(|M_j|-|Y_j|)\leqslant n-3-\tau,\qquad
 (u+1)n-\tau\leqslant nh.
\end{equation}

Fix $g\in Q$ with $s_g=u$ and put $v=g/2$.
For $i+j=u+2$, $i,j\geqslant1$, by \eqref{eq:off},
$$X_i\mathbin{\widehat{+}}Y_j\subseteq M_{u+1},\qquad
 X_i\cap(g-Y_j)\subseteq\{v\}.$$
Hence $\tau_i\geqslant-1$. If $\tau_i=-1$, by \eqref{eq:on},
$$
 u+2-b_v\leqslant i\leqslant a_v,\qquad
 a_v+b_v\leqslant u+2+\mathbf{1}_{A_v=B_v}.
$$
Thus at most two terms are negative. If two terms are negative, then
\begin{equation}\label{eq:negative}
 A_v=B_v,\qquad a_v=b_v=w=(u+3)/2,\qquad \tau_{w-1}=\tau_w=-1.
\end{equation}

\begin{lem}\label{lem:primetau}
Let $n$ be prime. If $b\leqslant u+1$ and $a+b\geqslant u+2$, then
$$|S|\geqslant k+\ell-2.$$
\end{lem}

\begin{proof}
Suppose, for a contradiction, that $|S|\leqslant k+\ell-3$.
For $u+2-b\leqslant i\leqslant a$, put $j=u+2-i$.
Since $X_i,Y_j\neq\emptyset$ and $g\notin M_{u+1}$, by \eqref{eq:odd} in $Q$,
\begin{equation}\label{eq:primetau-low}
 |M_{u+1}|\geqslant n-\tau_i-2-\mathbf{1}_{X_i=Y_j}.
\end{equation}

Suppose that two of the $\tau_i$ are negative. By \eqref{eq:negative}, $u$ is odd. Thus $u+2\leqslant h$. By \eqref{eq:off} and \eqref{eq:primetau},
$$X_w\mathbin{\widehat{+}}Y_w\subseteq M_{u+2},\qquad
 |M_{u+1}|+|M_{u+2}|\leqslant n-1.$$
If $X_{w-1}\neq Y_w$ or $X_w\neq Y_{w-1}$, by \eqref{eq:primetau-low},
$|M_{u+1}|\geqslant n-1$. Thus $M_{u+2}=\emptyset$ and $X_w=Y_w=\{v\}$.
Hence $X_{w-1}=Y_{w-1}=Q$. Since $b_0=1$, we have $w=2$ and $u=1$.
For $i\neq v$, $a_i=b_i=1$ and
$$A_i+B_v=S_{i+v}=A_v+B_i$$
since $s_{i+v}\leqslant2$. As $|B_v|=2$ and $h$ is odd,
$\operatorname{Stab}(B_v)=\{0\}$. Thus $A_i=B_i$ and $A=B$, a contradiction.

Otherwise
$$X_w\subseteq X_{w-1}=Y_w\subseteq Y_{w-1}=X_w,\qquad |X_w|=(n+1)/2.$$
By \eqref{eq:odd} and \eqref{eq:primetau},
$$n-1\geqslant n-3-\tau\geqslant|M_{u+1}|+|M_{u+2}|\geqslant2(n-2).$$
Thus $n=3$, $\tau=-2$ and $|M_{u+1}|=|M_{u+2}|=1$.
Since $b_0=1$, $w\geqslant3$ and $X_w=Y_w=\{1,2\}$.
Hence $s_0=u+2$ and $s_1=s_2=u$.
For $i=1,2$, by \eqref{eq:on},
$$2w\leqslant a_i+b_i\leqslant u+2+\mathbf{1}_{A_i=B_i}\leqslant2w.$$
Thus $A_i=B_i$ and $a_i=b_i=w$.
Since $0\notin X_{w-1}$, we have
$$w-2\geqslant a_0=3(u+1)+2-4w-1=2w-5.$$
Hence $w=u=3$, $a_0=1$ and $A_0+B_1=S_1=A_1+B_0=B_1$.
By \eqref{eq:local} and $|B_1|<h$, $\operatorname{Stab}(B_1)=\{0\}$.
Thus $A_0=B_0$ and $A=B$, a contradiction.

Let $i$ satisfy $\tau_i=\min\{\tau_t:u+2-b\leqslant t\leqslant a\}$ and put $j=u+2-i$.
For $t\neq i$, we have $\tau_t\geqslant0$. By \eqref{eq:primetau} and \eqref{eq:primetau-low},
$$n-\tau_i-3\leqslant |M_{u+1}|\leqslant\sum_{t=u+1}^h|M_t|
\leqslant n-\tau-3\leqslant n-\tau_i-3.$$
Thus $X_i=Y_j$, $\tau_t=0$ for $t\neq i$, and $\tau_i=n-2|X_i|\neq0$.
If $\tau_i>0$, by the choice of $i$, we have $u+2-b=i=a$.
If $\tau_i=-1$, by \eqref{eq:primetau}, $u+2\leqslant h$, $M_{u+2}=\emptyset$ and $|X_i|=|Y_j|=(n+1)/2$.
By \eqref{eq:off},
$$(X_{i+1}\mathbin{\widehat{+}}Y_j)\cup(X_i\mathbin{\widehat{+}}Y_{j+1})\subseteq M_{u+2}=\emptyset.$$
Hence $X_{i+1}=Y_{j+1}=\emptyset$, so $i=a$ and $j=b$.

Put $Z=X_a=Y_b$, $r=|Z|$ and $W=Q\setminus Z$.
Since $a+b=u+2$ and $\tau_t=0$ for $t\neq a$, we have
$$a_y=a-1,\qquad b_y=b-1\qquad(y\in W).$$
As $b_0=1<b$, we have $0\in W$, $b=2$ and $a=u$.
Put $J=2^{\wedge}Z$. By \eqref{eq:odd} and \eqref{eq:primetau},
$$2r-3\leqslant |J|\leqslant |M_{a+1}|\leqslant n-3-\tau_a=2r-3.$$
Thus $2\leqslant r\leqslant(n+1)/2$ and $s_z=a+\mathbf{1}_{z\in J}$ for $z\in Q$.

Write $B_y=\{v_y\}$ for $y\in W$. For $x\in Z$, $y\in W$, $x+y\notin J$, by \eqref{eq:off},
\begin{equation}\label{eq:ptmix}
 S_{x+y}=A_x+v_y,\qquad S_{x+y}=A_y+B_x\quad(a\geqslant2).
\end{equation}
Fix $x'\in Z$ and write $B_{x'}=\{b',b'+d\}$. By \eqref{eq:local}, $\langle d\rangle=H$.
For $x\in Z\setminus\{x'\}$, by \eqref{eq:off},
$$a+1\leqslant |A_x+B_{x'}|\leqslant s_{x+x'}=a+1.$$
Thus $|(A_x+d)\setminus A_x|=1$.
Since $|J|\leqslant n-2$, take $t\notin J\cup\{2x'\}$ and put $y=t-x'\in W$.
If $a\geqslant2$, by \eqref{eq:ptmix},
$$A_{x'}=A_y+B_{x'}-v_y,\qquad |(A_y+d)\setminus A_y|=1.$$
By \eqref{eq:one-step}, for $a\geqslant1$ all $A_x$, $x\in Z$, are translates of $\{id:0\leqslant i<a\}$.
Since $a<h$, by \eqref{eq:interval}, $\operatorname{Stab}(A_x)=\{0\}$.

If $n\geqslant5$, then $|W|\geqslant(n-1)/2\geqslant2$.
Since $0\in W$, $\{v_y:y\in W\}$ contains zero and a unit.
By \eqref{eq:ptmix} and Lemma \ref{lem:progression} with $I=W$,
$T_x=A_x$ for $x\in Z$ and $T_y=B_y$ for $y\in W$, $Z$ is an arithmetic progression.
For $n=3$, we have $Z=\{1,2\}$.
Write $Z=\{c+ie:0\leqslant i<r\}$. Index $A_{c+ie},B_{c+ie},S_{2c+ie}$ by $i$.
Then $Z=[0,r-1]$, $W=[r,n-1]$ and $J=[1,2r-3]$.
Write $A_1=A_0+\alpha$. For $2r-2\leqslant t<n$ and $0\leqslant x<r-1$, put $y=t-x$.
Since $t,y\in W$, by \eqref{eq:ptmix},
$$A_{x+1}+v_y=S_{t+1}=A_1+v_t=A_0+v_t+\alpha=S_t+\alpha=A_x+v_y+\alpha.$$
Thus
\begin{equation}\label{eq:ptshift}
 A_{x+1}=A_x+\alpha,\qquad S_{t+1}=S_t+\alpha.
\end{equation}

For $a\geqslant2$, by \eqref{eq:ptmix} and \eqref{eq:ptshift},
$$A_y+B_{x+1}=S_{t+1}=S_t+\alpha=A_y+B_x+\alpha.$$
If $a=2$, then $|A_y|=1$ and $B_{x+1}=B_x+\alpha$.
If $a\geqslant3$, then $2\leqslant |A_y|=a-1\leqslant h-2$ and
$$|A_y+B_x|=|A_y+B_{x+1}|=|A_y|+1.$$
By \eqref{eq:one-step} and \eqref{eq:interval}, the differences of the two elements of $B_x$ and $B_{x+1}$ are equal up to sign. Thus $B_{x+1}=B_x+\alpha$ since $\operatorname{Stab}(S_t)=\{0\}$.
For $a=1$, since $s_{2x+1}=2$, we have
$$A_x+B_{x+1}=S_{2x+1}=A_{x+1}+B_x=A_x+B_x+\alpha.$$
Thus $B_{x+1}=B_x+\alpha$ for $0\leqslant x<r-1$ in all cases.

For $y\in W$, take $x=\max\{0,2r-2-y\}$. Then $x\in Z$ and $2r-2\leqslant x+y<n$.
By \eqref{eq:ptmix} and \eqref{eq:ptshift},
$$A_0+v_y=S_{x+y}-x\alpha=S_n+(y-n)\alpha.$$
If $A_0=B_0$, then $a=2$ and $A_x=B_x$ for all $x\in Z$.
By \eqref{eq:ptmix}, $A_y+B_x=v_y+B_x$. Since $|A_y|=1$ and $\operatorname{Stab}(B_x)=\{0\}$,
$A_y=B_y$ for $y\in W$, a contradiction.

By \eqref{eq:on}, $a\leqslant|A_0\mathbin{\widehat{+}}B_0|\leqslant s_n=a$.
Thus
$$S_{2r-2}=A_{r-1}\mathbin{\widehat{+}}B_{r-1}
 =S_n+(2r-2)\alpha.$$
By \eqref{eq:ptshift}, $S_n=S_{2r-2}+(n-2r+2)\alpha$. Hence $n\alpha=0$.
Since $\operatorname{Stab}(A_0)=\{0\}$, we have $v_y-v_r=(y-r)\alpha$ for all $y\in W$.
If $n\geqslant5$, the singleton fibres of $B$ contain zero and a unit, contrary to
$$\{v_y:y\in W\}\subseteq v_r+\langle\alpha\rangle,\qquad |\langle\alpha\rangle|\leqslant n<m.$$

Let $n=3$. In the original notation, $B_0=\{0\}$ and $S_i=A_i$ for $i=1,2$ by \eqref{eq:ptmix}.
Since $3\alpha=0$ and $\alpha\notin H$, we have $3\nmid h$.
Let $\rho:\mathbb Z_{3h}\longrightarrow\mathbb Z_h$ be reduction modulo $h$. Then
$$\rho(A_1)=\rho(A_2)=R,\qquad \rho(B_1)=\rho(B_2)=\{v,w\},$$
where $|R|=a$ and $v,w,w-v$ generate $\mathbb Z_h$.
Since $A_1\mathbin{\widehat{+}}B_1\subseteq S_2=A_2$ and $\rho$ is injective on each $H$-coset,
$$(R\setminus\{t\})+t\subseteq R\qquad(t=v,w).$$
As $0<|R|<h$, we have $(R+t)\setminus R=\{2t\}$ for $t=v,w$.
Thus $v,w\in R$ and $2v,2w\notin R$, so $2\leqslant |R|\leqslant h-2$.
Since $R$ is an arithmetic progression with difference $w-v$, by \eqref{eq:interval},
$$\{v,w\}=\{w-v,v-w\}.$$
Hence $w-v=\pm2(w-v)$, contrary to $h>1$ and $3\nmid h$.

This completes the proof of Lemma \ref{lem:primetau}.
\end{proof}

\begin{lem}\label{lem:comptau}
Let $n$ be composite. If $a+b\geqslant u+2$, then
$$|S|\geqslant k+\ell-2.$$
\end{lem}

\begin{proof}
Suppose, for a contradiction, that $|S|\leqslant k+\ell-3$.
Let $q$ be the least prime divisor of $n$, $K=q\mathbb Z_n$ and $d=|K|=n/q$.
Since $Y\cap K=\{0\}$ and $b_0=1$, we have
$$|Y|\leqslant n-d+1,\qquad Y_2\subseteq Q\setminus K,\qquad |X|\geqslant d+1.$$
For $u+2\leqslant j\leqslant b$, by \eqref{eq:off}, $X\mathbin{\widehat{+}}Y_j\subseteq M_j\neq Q$.
By Proposition \ref{pro:universal},
\begin{equation}\label{eq:highcomptau}
 |M_j|-|Y_j|\geqslant |X|-d\geqslant1.
\end{equation}

If $a\leqslant u$, then $\tau_{u+1}=n-|Y|\geqslant d-1$.
Take $i$ with $\max\{1,u+2-b\}\leqslant i\leqslant a$ for which $\tau_i$ is least.
By \eqref{eq:negative}, $\tau-\tau_i\geqslant\tau_{u+1}-1\geqslant d-2$.
By \eqref{eq:primetau}, \eqref{eq:highcomptau} and Proposition \ref{pro:universal},
$$n-3-\tau\geqslant|M_{u+1}|\geqslant n-\tau_i-d\geqslant n-2-\tau,$$
a contradiction. Thus $a=u+1$.

Suppose that $\tau_i=-1$ for some $i$. By Lemma \ref{lem:boundary} applied to $X_i,Y_{u+2-i}$, we have $|M_{u+1}|\geqslant n-2$.
By \eqref{eq:primetau} and \eqref{eq:highcomptau},
$$0\leqslant\sum_{j=u+2}^h(|M_j|-|Y_j|)\leqslant-1-\tau\leqslant1.$$
Thus $\tau<0$ and $u+2\leqslant h$.
If $b\leqslant u+1$, then $Y_{u+2}=\emptyset$. Since $Y_2\neq\emptyset$, by \eqref{eq:off},
$$-1-\tau\geqslant |M_{u+2}|\geqslant |X_a\mathbin{\widehat{+}}Y_2|
 \geqslant |X_a|-1\geqslant d-2-\tau_a\geqslant1-\tau_a.$$
Hence $\tau-\tau_a\leqslant-2$. By \eqref{eq:negative}, $\tau_{w-1}=\tau_w=-1$ and $a_v=b_v=w<a$.
Thus $v\in Y_2\setminus X_a$ and
$$|M_{u+2}|\geqslant|X_a+v|=|X_a|\geqslant d-1-\tau_a\geqslant-\tau,$$
a contradiction.

Let $b\geqslant u+2$. By \eqref{eq:highcomptau},
$$1\geqslant-1-\tau\geqslant |M_{u+2}|-|Y_{u+2}|\geqslant |X|-d\geqslant1.$$
Hence $\tau=-2$, $|X|=d+1$ and $|M_{u+1}|=n-2$.
Since $\tau=-2$, by \eqref{eq:negative}, $w\geqslant2$ and
$$n+1=|X_{w-1}|+|Y_w|\leqslant |X|+|Q\setminus K|=n+1.$$
Thus $Y_w=Q\setminus K$. Since $X_{w-1}\cap(g-Y_w)=\{v\}$,
$X_{w-1}=(g+K)\mathbin{\dot\cup}\{v\}$.
For $z\notin g+K$, we have $z-(g+K)\subseteq Y_w$ and $|K|\geqslant3$.
For $z\in(g+K)\setminus\{g\}$, we have $z-v\in(v+K)\setminus\{v\}\subseteq Y_w$.
Hence
$$Q\setminus\{g\}\subseteq X_{w-1}\mathbin{\widehat{+}}Y_w\subseteq M_{u+1},$$
a contradiction.

Let $\tau_i\geqslant0$ for all $i$. By \eqref{eq:primetau}, \eqref{eq:highcomptau} and \eqref{eq:odd} in $Q$,
$$n-3-\tau\geqslant |M_{u+1}|\geqslant n-2-\tau_a-\mathbf{1}_{X_a=Y}
 \geqslant n-3-\tau.$$
Thus $X_a=Y$, $b\leqslant u+1$ and $\tau_i=0$ for $i\neq a$.
If $u+2\leqslant h$, then $\emptyset\neq Y\mathbin{\widehat{+}}Y_2\subseteq M_{u+2}=\emptyset$.
Hence $h=a=u+1$. Put $r=|Y|$. By \eqref{eq:odd} in $Q$,
$$2r-3\leqslant|2^{\wedge}Y|\leqslant|M_h|=2r-3.$$
For $y\in Y_2$ and $t\in\pi^{-1}(2y)$, we have $|A_y\cap(t-B_y)|=b_y\geqslant2$.
Thus $2y\in M_h$. By \eqref{eq:off},
$$X_u+Y_2\subseteq M_h,\qquad |X_u|+|Y_2|=n-\tau_u=n.$$
Put $C=Q\setminus M_h$ and $L=\operatorname{Stab}(Y_2)$. For $c\in C$, we have
$$z-Y_2=Q\setminus X_u=c-Y_2\quad(z\in C),\qquad C\subseteq c+L.$$

Since $L\subsetneq Q$, $Y\cap L=\{0\}$. For each $L$-coset $P$,
$$|Y\cap P|+|Y\cap(c-P)|\leqslant |L|+\mathbf{1}_{c/2\in P},$$
since $Y\cap(c-Y)\subseteq\{c/2\}$.
If $c\in L$, then $c/2\in L$. Summing over $P\neq L$, we have
$$2r\leqslant n-|L|+2,\qquad |C|=n-2r+3\geqslant |L|+1,$$
a contradiction. If $c\notin L$, then $0\notin C$ and $Y\setminus\{0\}\subseteq M_h$.
Hence $|Y\cap(c+L)|\leqslant|L|-|C|$.
Summing over $P\neq L,c+L$, we have
$$2r\leqslant n-2|L|+1+2(1+|L|-|C|),\qquad |C|=n-2r+3\geqslant2|C|,$$
again a contradiction.

This completes the proof of Lemma \ref{lem:comptau}.
\end{proof}

\section{Proof of Theorem \ref{thm:main}}\label{sec:proofs}
We may assume that $0\in B$ and $\gcd(b,m)=1$ for all $b\in B\setminus\{0\}$.
Write $k=|A|$, $\ell=|B|$ and $S=A\mathbin{\widehat{+}}B$.

{\bf Case 1}. $m$ is odd. Then $\varepsilon(B)=0$. We proceed by induction on $m$.
For prime $m$, the result follows from Theorem \ref{thm:prime}.
Suppose that $m$ is composite and that Theorem \ref{thm:main} holds for all odd integers $m'$ with $3\leqslant m'<m$.

For any such $m'$, let $C\subseteq\mathbb Z_{m'}$ satisfy Chowla's condition. If $|C|\geqslant2$, take $x\in C$. By the induction hypothesis,
$$|2^{\wedge}C|=|(C\setminus\{x\})\mathbin{\widehat{+}}C|
\geqslant\min\{m',2|C|-3\}.$$
This inequality holds trivially for $|C|=1$. Thus \eqref{eq:odd} holds for $n=m'$.

Suppose, for a contradiction, that
\begin{equation}\label{eq:failure}
 |S|<m,\qquad |S|\leqslant k+\ell-3.
\end{equation}
By \eqref{eq:two}, $\ell\geqslant3$. Put
$$h=\min\{\operatorname{ord}(y-y'):y,y'\in B,\ y\neq y'\}.$$
If $h=m$, then $\gcd(y-y',m)=1$ for all distinct $y,y'\in B$.
Thus reduction modulo any prime divisor of $m$ is injective on $B$, contrary to Proposition \ref{pro:strong} and \eqref{eq:failure}.

Let $h<m$, $n=m/h$ and $H=n\mathbb Z_m$. We use the notation of Section \ref{sec:fibres}.
Since $\mathbb Z_m$ has a unique subgroup of order $h$, there exist distinct $y,y'\in B$ with $y-y'\in H$. Hence $b\geqslant2$.
For all $j\in Y$ and distinct $y,y'\in B_j$, we have
$$h\leqslant\operatorname{ord}(y-y')\leqslant|H|=h.$$
Thus \eqref{eq:local} holds. Since $3\leqslant n,h<m$, \eqref{eq:odd} holds in both $\mathbb Z_n$ and $H$.

By \eqref{eq:failure} and Lemmas \ref{lem:asym-small} and \ref{lem:largeA}, we have
$$|X|+|Y|\geqslant n+2,\qquad 1\leqslant u<h,\qquad a\leqslant u+1.$$
Since
$$nu\leqslant|S|\leqslant k+\ell-3\leqslant n(a+b)-3,$$
we have $a+b\geqslant u+1$. By Lemma \ref{lem:rectangle} and \eqref{eq:failure}, $a+b\geqslant u+2$.
If $n$ is prime, then by Lemma \ref{lem:largeB} and \eqref{eq:failure}, $b\leqslant u+1$.
Thus by Lemma \ref{lem:primetau}, $|S|\geqslant k+\ell-2$, a contradiction.
If $n$ is composite, Lemma \ref{lem:comptau} contradicts \eqref{eq:failure}.
This completes the induction.

{\bf Case 2}. $m$ is even. Write $m=2n$ and put $U=B\setminus\{0\}$. Then $U\subseteq1+2\mathbb Z_m$.
By \eqref{eq:two}, we may assume that $\ell\geqslant3$.

Put $u=|U|$ and $\varepsilon=\varepsilon(B)$.
Write
$$E=A\cap 2\mathbb Z_m,\quad O=A\setminus E,\quad e=|E|,\quad o=|O|,$$
$$S_e=S\cap 2\mathbb Z_m,\qquad S_o=S\setminus S_e.$$
Then
\begin{equation}\label{eq:parity}
 S_o=O\cup(E+U),\qquad
 S_e=(E\setminus\{0\})\cup(O\mathbin{\widehat{+}}U).
\end{equation}
Suppose, for a contradiction, that
$$|S|<m,\qquad |S|\leqslant e+o+u-2-\varepsilon.$$
If $E=\emptyset$, take $a\in O$. By \eqref{eq:parity},
$$|S|\geqslant o+|a+(U\setminus\{a\})|\geqslant o+u-1,$$
a contradiction. Thus $E\neq\emptyset$.

If $|S_o|=n$, then $n+e-1\leqslant|S|\leqslant e+o+u-2-\varepsilon$.
Thus $o+u\geqslant n+1+\varepsilon$ and $O\cap(-U)\neq\emptyset$.
Since $m>2$ and $\gcd(b,m)=1$ for all $b\in U$, we have $0\in O\mathbin{\widehat{+}}U$.
Hence $E\subseteq S_e$ and $n+e\leqslant|S|$, so $o+u\geqslant n+2+\varepsilon$.
For each $z\in 2\mathbb Z_m$,
$$|O\cap(z-U)|\geqslant o+u-n\geqslant2+\varepsilon>|\{b\in U:2b=z\}|.$$
Thus $S_e=2\mathbb Z_m$ and $|S|=m$, a contradiction.

Let $H=\operatorname{Stab}(E+U)$ and $h=|H|$. Then $H\subseteq 2\mathbb Z_m$.
Put
$$V=O\cap(E+U),\quad T=V+H,\quad d_E=|E+H|-e,\quad d_U=|U+H|-u.$$
By Lemma \ref{lem:Kneser} and \eqref{eq:parity},
$$|S_o|=|E+U|+o-|V|\geqslant e+u+d_E+d_U-h+o-|V|.$$
Hence
\begin{equation}\label{ceh:even-upper}
 |S_e|\leqslant|V|+h-d_E-d_U-2-\varepsilon.
\end{equation}

Let $b\in U$ and put $d_b=|(b+H)\setminus U|$.
If $E\cup(V+U)\subseteq T+b$, then $T\neq\emptyset$ and $T+U=V+U+H\subseteq T+b$. Hence
$$T\subseteq E+U\subseteq T+b+U\subseteq T+2b.$$
Thus $T=T+2b$. Since $\langle2b\rangle=2\mathbb Z_m$, we have $T=1+2\mathbb Z_m$,
contrary to $T\subseteq E+U\subseteq S_o$ and $|S_o|<n$.

If $x\in E\setminus(T+b)$, then
$$|S_e\setminus(T+b)|\geqslant |(x+H)\cap(E\setminus\{0\})|\geqslant h-d_E-1.$$
If $v\in V$, $c\in U$ and $v+c\notin T+b$, then $c+H\neq b+H$ and
$$v+((c+H)\cap(U\setminus\{v\}))\subseteq S_e\setminus(T+b).$$
Thus $|S_e\setminus(T+b)|\geqslant h-d_c-1$, where $d_c=|(c+H)\setminus U|\leqslant d_U-d_b$.
Since $d_b\leqslant d_U$, in either case
$$|S_e\setminus(T+b)|\geqslant h-d_E-d_U+d_b-1.$$
Noting that $(V\setminus\{b\})+b\subseteq S_e\cap(T+b)$, by \eqref{ceh:even-upper}, we have
$$|V|-1\leqslant|V\setminus\{b\}|\leqslant|S_e\cap(T+b)|\leqslant|V|-1-d_b-\varepsilon.$$
Thus $d_b=\varepsilon=0$, $b\in V$ and $S_e\cap(T+b)=(V\setminus\{b\})+b$.
Since $b\in U$ is arbitrary,
$$U+H=U\subseteq V,\qquad (2\cdot U)\cap S_e=\emptyset.$$
If $t\in H\setminus\{0\}$, then $b+t,b-t\in U$ and $2(b+t)\neq2b$ since $\varepsilon=0$.
Hence $b+t\neq b-t$ and $2b=(b+t)+(b-t)\in S_e$, a contradiction.

Thus $h=1$. By \eqref{eq:parity} and \eqref{ceh:even-upper},
$$o-1=|(O\setminus\{b\})+b|\leqslant |S_e|\leqslant |V|-1\leqslant o-1.$$
Hence $O=V$ and
\begin{equation}\label{eq:even-equality}
 O\subseteq E+U,\qquad S_e=(O\setminus\{b\})+b\quad (b\in U).
\end{equation}

Let $b,c\in U$ with $b\neq c$. Put $t=c-b$ and $K=\langle t\rangle$.
Since $2b\neq2c$, we have $|K|\geqslant3$. By \eqref{eq:even-equality},
$$O+b=S_e\mathbin{\dot\cup}\{2b\},\qquad O+c=S_e\mathbin{\dot\cup}\{2c\}.$$
Hence
$$O\setminus(O+t)=\{b\},\qquad (O+t)\setminus O=\{b+2t\}.$$
By \eqref{eq:one-step}, $O\cap(b+K)=\{b,c\}$. Put $D=O\setminus\{b,c\}$.
Then $D+t=D$, so $D+K=D$.
If $a\in U\setminus\{b,c\}$, then $a+K\subseteq D$.
By \eqref{eq:even-equality},
$$\begin{aligned}
 |S_e\cap(a+b+K)|&=|(O\setminus\{b\})\cap(a+K)|=|K|,\\
 |S_e\cap(a+b+K)|&=|(O\setminus\{a\})\cap(b+K)|=2,
\end{aligned}$$
a contradiction. Thus $U=\{b,c\}$.

By \eqref{eq:parity} and \eqref{eq:even-equality},
$$E\subseteq\{0,b+c\}\cup(D+b).$$
Since $D+t=D$,
$$D\subseteq O\subseteq E+U\subseteq U\cup\{2b+c,b+2c\}\cup(D+2b).$$
Thus $D\setminus(D+2b)\subseteq\{2b+c,b+2c\}$.
Since $D+K=D$, we have $|K|\mid|D\setminus(D+2b)|$. Hence $D=D+2b$.
Since $\langle2b\rangle=2\mathbb Z_m$ and $b\notin D$, we have $D=\emptyset$.
Thus $O=U$ and $E\subseteq\{0,b+c\}$.
Since $A\neq B$ and $E\neq\emptyset$, we have $0\neq b+c\in E$.
Since $2b,2c\neq0$, we have $(b+c+U)\cap U=\emptyset$. By \eqref{eq:parity},
$$U\mathbin{\dot\cup}(b+c+U)\subseteq S_o,\qquad b+c\in S_e.$$
Thus
$$5\leqslant |S_o|+|S_e|=|S|\leqslant e+o+u-2\leqslant4,$$
a contradiction.

This completes the proof of Theorem \ref{thm:main}.

\section*{Use of artificial intelligence}
OpenAI Codex was used in developing and checking the proofs and in preparing the manuscript.

\end{document}